\documentclass[11pt,reqno]{amsart}
\usepackage[T1]{fontenc}
\usepackage{todonotes}
\usepackage{tikz}
\usepackage{lmodern,mathtools,amssymb,microtype,enumitem,xcolor}
\DeclareMicrotypeSet[expansion]{bodytext}{encoding=T1,family={rm*,sf*}}
\UseMicrotypeSet[expansion]{bodytext}
\definecolor{blueink}{rgb}{0.05,0.22,0.41}
\usepackage[unicode,colorlinks=true,linkcolor=blueink,citecolor=blueink,
urlcolor=blueink,bookmarksnumbered=true,pdftitle={Entropy and unstable dimension of singular hyperbolic chain recurrence classes},pdfauthor={Ming Li, Fan Yang, Jiagang Yang and Rusong Zheng}]{hyperref}
\allowdisplaybreaks[1]
\setlist[enumerate]{label=\textup{(\roman*)},ref=\roman*,leftmargin=2.1em,itemsep=3pt,topsep=4pt}
\numberwithin{equation}{section}
\newtheorem{mt}{Theorem}

\newtheorem{prop}{Proposition}[section]
\newtheorem{lem}[prop]{Lemma}

\theoremstyle{remark}

\newcommand{\eps}{\varepsilon}
\newcommand{\R}{\mathbb R}
\newcommand{\Z}{\mathbb Z}

\newcommand{\F}{F^{cu}}
\newcommand{\Es}{E^{ss}}

\newcommand{\hl}{h_{\rm top}}
\newcommand{\wh}{\widehat}
\newcommand{\ub}{\overline{\dim}_{B}}
\newcommand{\lb}{\underline{\dim}_{B}}

\newcommand{\diam}{\operatorname{diam}}
\newcommand{\dist}{\operatorname{dist}}
\newcommand{\supp}{\operatorname{supp}}
\newcommand{\Sing}{\operatorname{Sing}}

\newcommand{\Inv}{\operatorname{Inv}}
\newcommand{\du}{d^u_{\sigma}}
\newcommand{\Star}{\mathfrak X^1_*(M)}
\newcommand{\cR}{\mathcal R}

\newcommand{\Eu}{E^u}
\newcommand{\Ews}{E^{ws}}
\newcommand{\Ess}{E^{ss}}
\newcommand{\Fcu}{F^{cu}}

\newcommand{\CR}{\operatorname{CR}}
\theoremstyle{plain}
\newtheorem{maincor}[mt]{Corollary}
\newif\ifincludeTheoremD
\includeTheoremDfalse
\begin{document}
\title[Entropy and unstable dimension]{Entropy and unstable dimension of singular hyperbolic chain recurrence classes}
\author[M. Li]{Ming Li}
\address{School of Mathematical Sciences, Nankai University, Tianjin, China}
\email{limingmath@nankai.edu.cn}

\author[M.J. Pacifico]{Maria Jose Pacifico}
\address{Instituto de Matem\'atica, Universidade Federal do Rio de Janeiro, C. P. 68.530, CEP 21.945-970,  Rio de Janeiro, RJ, Brazil.}
\email{pacifico@im.ufrj.br }
\author[F. Yang]{Fan Yang}
\address{Department of Mathematics, Wake Forest University, Winston-Salem, NC, USA}
\email{yangf@wfu.edu}
\author[J. Yang]{Jiagang Yang}
\address{Departamento de Geometria, Instituto de Matem\'atica e Estat\'istica, Universidade Federal Fluminense, Niter\'oi, Brazil}
\email{jiagangyang@id.uff.br }
\author[R. Zheng]{Rusong Zheng}
\address{Department of Mathematics, Southern University of Science and Technology, Shenzhen, China}
\email{zhengrs@sustech.edu.cn}
\date{December 21, 2026}
\thanks{Pacifico’s work was partially supported by CAPES-Finance Code 001, CNPq Projeto Universal No. 404943/2023-3, CNPq-Brazil grant 307776/2019-0 and by
	Foundation for Research Support of the State of Rio de Janeiro (FAPERJ) grant CNE
	E-26/202.850/2018(239069). J.\ Yang's work was
	partially supported by CAPES-Finance Code 001, CNPq-Brazil grant 312054/2023-8,
	CNPq-Projeto Universal No. 404943/2023-3, PRONEX and
	MATH-AmSud 220029. F.\ Yang’s work was partially supported by National Science
	Foundation (NSF) grant DMS-2418590 and the Fulbright--Jacob Palis Award.}
\begin{abstract}
We prove that for $C^1$ generic vector fields, every nontrivial
singular hyperbolic chain recurrence class $C$ containing a singularity
satisfies
\[
                 \hl(X|_C)\ge\lambda(1+d^u(C)),
\]
where $\lambda$ is a sectional expansion rate and $d^u(C)$ is a
transverse dimension defined on the unstable manifolds of the
singularities in $C$. In particular, $C$ has topological
entropy at least $\lambda$ even when this dimension is zero. A more general estimate takes into account the
dimension of the section on which we measure the transverse dimension.
As a consequence, we prove that a $C^1$ generic star flow has only
finitely many chain recurrence classes and that each nontrivial
class is an isolated homoclinic class. This settles the generic
finiteness of chain recurrence classes as conjectured by Gan et al.~\cite{ZGW}.

We also obtain an entropy bound for individual vector fields
when the class of a singularity remains nontrivial under perturbations.
\ifincludeTheoremD
In both cases we give a refinement in terms of the positive Lyapunov
exponents of a certain ergodic measure on the class.
\fi
\end{abstract}
\maketitle
\setcounter{tocdepth}{1}
\tableofcontents

\section{Introduction}\label{intro}
Smale's spectral decomposition theorem~\cite[p.~777]{Smale} states that the
nonwandering set of an Axiom A diffeomorphism is the disjoint union
of finitely many hyperbolic basic sets. Each of these sets is isolated
and topologically transitive. Smale also proved the corresponding
theorem for Axiom A flows. In the nonsingular case, each basic set is the
homoclinic class of a hyperbolic periodic orbit. Under the no-cycle
condition the nonwandering set coincides with the chain recurrent
set, and the basic sets are precisely the chain recurrence classes.

In this paper we are interested in the following question: to what
extent does this description remain valid for a flow with singularities
if we only assume that all its critical elements are hyperbolic and
that this property persists under $C^1$ perturbations?

\subsection{From the stability conjecture to star flows}
Let $M$ be a closed Riemannian manifold and $\mathfrak X^1(M)$ the
space of $C^1$ vector fields on $M$. We say that $X\in\mathfrak X^1(M)$
is a \emph{star vector field} if there is a neighborhood $\mathcal V$
of $X$ such that every singularity and every periodic orbit of every
$Y\in\mathcal V$ is hyperbolic. We denote the set of star vector
fields by $\Star$. For diffeomorphisms the definition is the same,
with the condition imposed on periodic points.

The star property played an important role in the study of the stability conjecture.
Recall that structural stability requires the dynamics of all nearby
systems to be topologically equivalent on the whole manifold. For
$\Omega$-stability one requires this equivalence only on the
nonwandering sets. Smale~\cite{SmaleOmega} for diffeomorphisms and
Pugh and Shub~\cite{PuSh} for flows proved that Axiom A together
with the no-cycle condition implies $\Omega$-stability. The converse
was one of the stability conjectures of Palis and Smale~\cite{PaSm}.

An important observation is that $\Omega$-stability implies the
star property~\cite{Franks,Liao}. This suggested a natural next step: can one recover Axiom A and the no-cycle condition
from the robust hyperbolicity of the critical elements alone?
The difficulty is that the definition gives hyperbolicity orbit-wise, yet the constants may not be uniform across different critical elements. %One has to obtain estimates which are uniform even as the periods tend to infinity.

Following the work of Pliss, Liao and Ma\~n\'e~\cite{Pliss,LiaoII,Mane},
the question was answered affirmatively for diffeomorphisms by
Aoki~\cite{Aoki} and Hayashi~\cite{Hayashi}. For nonsingular flows
the problem posed by Liao and Ma\~n\'e was solved by Gan and
Wen~\cite{GanWen}. Thus in both cases the star property turns out to be sufficient for the spectral decomposition described above. For the solutions
of the $C^1$ stability and $\Omega$-stability conjectures themselves
we refer to Ma\~n\'e~\cite{ManeStab} and Palis~\cite{Palis} for
diffeomorphisms, and Hayashi~\cite{HayashiFlow} and Gan-Wen \cite{GanWen} for flows.

For singular flows the situation is quite different. The geometric
Lorenz flow~\cite{GuckWilliams} satisfies the star condition in its
trapping region, yet the attractor contains a singularity accumulated
by regular periodic orbits. This prevents the flow from being uniformly hyperbolic.
Furthermore, even for a star flow satisfying Axiom A, the no-cycle
condition can fail, as was shown by Li and Wen~\cite{LiWen}.

These examples suggest two separate questions:
the hyperbolicity of individual chain recurrence classes, 
and the number of such classes.

For three-dimensional flows, Morales, Pacifico and Pujals
\cite{MPP,MPP04} introduced singular hyperbolicity and proved that
a nontrivial robustly transitive set containing a singularity is a
singular hyperbolic attractor or repeller. In higher dimensions the
corresponding notion is sectional hyperbolicity~\cite{LGW,MM,ZGW}.
Zhu, Gan and Wen~\cite{ZGW} conjectured that every star flow has
only finitely many chain recurrence classes. They also conjectured
sectional hyperbolicity, up to time reversal, on each nontrivial
class. See
\cite[\S1]{SGW} and \cite[Conjecture 1.1]{PYY23}.

Shi, Gan and Wen~\cite[Theorem A]{SGW} proved that for $C^1$ generic star
flows the latter assertion holds for a nontrivial class whose singularities
all have the same stable index. However, singularities of different
indices can belong to the same class~\cite{BdL,daLuz}. To allow for this possibility, Bonatti and da Luz~\cite{BdL}
introduced multi-singular hyperbolicity.

The finiteness question admits a reduction from the entropy perspective.
Pacifico, Yang and Yang proved in
\cite[Theorem A]{PYY23} that for a $C^1$ generic star flow every
nontrivial chain recurrence class $C$ satisfies one of the following.
\begin{enumerate}
\item $C$ has positive topological entropy, contains a periodic orbit
and is isolated.
\item $C$ has zero topological entropy and is sectional hyperbolic for
$X$ or $-X$. Every ergodic measure supported on $C$ is a Dirac
measure at a singularity.
\end{enumerate}
If there were infinitely many classes, a Hausdorff limit of distinct
classes would be contained in a single nonisolated class. Thus it
suffices to rule out the second case. The point is that in this case the class must be sectional hyperbolic. By the main result of \cite{PYY21,PYYZ}, the class is robustly Komuro expansive, and consequently the entropy varies upper semicontinuously. This will be one of the main ingredients of the current paper. 

\subsection{Entropy of a singular hyperbolic chain recurrence class}
We are thus led to the following question, which can be stated without
the star assumption.
\begin{quote}
\emph{For a $C^1$ generic vector field, does every nontrivial singular
hyperbolic chain recurrence class containing a singularity have
positive topological entropy?}
\end{quote}
Here a class is \emph{nontrivial} if it is
neither a singularity nor a periodic orbit. We use the term singular
hyperbolicity in the sectional sense specified below.

For a Lyapunov stable class, an affirmative answer was obtained in
\cite[Theorem C]{PYY21} without any genericity assumption. In fact,
given a neighborhood of the class, one can take a disk tangent to
the center-unstable cone whose forward iterates stay in this
neighborhood. The volume growth of these iterates gives a lower
bound on the entropy. In dimension at least three, for a $C^1$ open and dense set of
vector fields, \cite[Theorem B]{PYYduke} gives uniqueness of the
equilibrium state on each sectional-hyperbolic attractor for every
H\"older potential such that point masses on singularities are not equilibrium states.

For a general class $C$ even the unstable manifold of a singularity
$\sigma\in C$ need not be contained in $C$. What is true is that
$W^u(\sigma)$ meets $C$ at a regular point (Lemma~\ref{lem:exit}).
On a cross section to the flow this gives, a priori, only one point.
Our main result shows that, $C^1$ generically, this already gives
the same lower bound on the entropy as in \cite{PYY21}. Moreover,
the dimension of the set of such points gives a further contribution
to the entropy.

Let us introduce some notation. For $X\in\mathfrak X^1(M)$ denote by
$(f_t)_{t\in\R}$ the flow generated by $X$ and by $\Sing(X)$ the set
of its singularities. We write $x_t=f_t(x)$ and
$\hl(X|_C)=\hl(f_1|_C)$. Let $C$ be a nontrivial chain recurrence
class. We say that $C$ is singular hyperbolic for $X$
if all singularities in $C$ are hyperbolic, and there is a dominated splitting
$T_CM=\Es\oplus F$, $F=\F$, with $\Es$ uniformly contracting,
$\dim F=k+1\ge2$, and
\begin{equation}\label{sectional}
  |\det(Df_t(x)|_P)|\ \ge\ c e^{\lambda t}
  \quad (x\in C,\ P\subset F(x),\ \dim P=2,\ t\ge0)
\end{equation}
for some $c,\lambda>0$. We call $\lambda$ a sectional expansion rate
and always use the time direction for which \eqref{sectional} holds.

For $U\subset M$, denote by $\Inv_X U=\bigcap_{t\in\R}f_t(U)$ the
maximal invariant set of $X$ in $U$. Given a compact disk or sphere
$\Sigma$ transverse to the flow and meeting $C$, we define
\begin{equation}\label{e.d}
 d(\Sigma,C)=\inf_U\lb\big(\Sigma\cap\Inv_X U\big),
\end{equation}
where $\lb$ denotes the lower box dimension and the infimum is taken
over all compact neighborhoods $U$ of $C$.

Let $\sigma\in C$ be a singularity. Suppose that the $\ell$ largest
real parts of the eigenvalues of $DX(\sigma)$, counted with
multiplicity, are positive and separated by a strict gap from the
remaining ones. We call the corresponding strong unstable manifold
the \emph{fast unstable manifold of rank $\ell$}.

For $1\le\ell\le k$ with this spectral gap, take a small
$(\ell-1)$-dimensional outgoing sphere $S_{\sigma,\ell}$ in the
local fast unstable manifold of $\sigma$.
It is transverse to the flow and meets each orbit of the punctured germ
once. For $\ell = k$ we write $S_\sigma=S_{\sigma,k}$
and $\du(C)=d(S_\sigma,C)$.
Denote by $\mathcal T(C)$ the family of all such outgoing spheres
$\Sigma=S_{\sigma,\ell}$ satisfying $\Sigma\cap C\ne\varnothing$.
By Lemmas~\ref{lem:exit} and~\ref{lem:sigma}, the full unstable manifold
of each singularity in $C$ has dimension $k$ and $S_\sigma\in\mathcal T(C)$.
%We do not assume any further dominated splitting of $F$ on $C$.

For a class containing a singularity, put
\begin{equation}\label{du}
 d^u(C)=\max_{\sigma\in C\cap\Sing(X)}\du(C).
\end{equation}
In particular one has $0\le d^u(C)\le k-1$.

Now we are ready to state the main result.

\begin{mt}\label{a}
There is a residual subset $\cR$ of $\mathfrak X^1(M)$ such that for
every $X\in\cR$ and every nontrivial singular hyperbolic chain recurrence
class $C$ containing a singularity, it holds that
\begin{equation}\label{basic}
 {\displaystyle \hl(X|_C)\ \ge\ \lambda\big(1+d^u(C)\big).}
\end{equation}
More generally, for every $\Sigma\in\mathcal T(C)$, we have
\begin{equation}\label{codim}
 \hl(X|_C)\ \ge\ \lambda\big(k-\dim\Sigma+d(\Sigma,C)\big).
\end{equation}
If $C$ is isolated then
$d(\Sigma,C)=\lb(\Sigma\cap C)$.
\end{mt}

A similar perturbation near a periodic orbit $\gamma\subset C$
extends the entropy bound \eqref{codim} to any sufficiently small
fast unstable disk $\Sigma$ of dimension $1\le\ell<k$ centered
at a point of $\gamma$ and meeting $C\setminus\gamma$, even when
$C$ has no singularities.

In an earlier unpublished manuscript \cite{LYYZ26}, the authors obtained
a similar estimate in terms of a lower box dimension $d^{cu}(C)$
along center-unstable disks transverse to the flow. More precisely,
we proved that
\[
                   \hl(X|_C)\ge\lambda d^{cu}(C)
\]
for every nontrivial singular hyperbolic chain recurrence class
of a $C^1$ vector field, without any genericity assumption. This result applies to the example in Section \ref{sec:geometry}. 
When $d^{cu}(C)=0$, however, the estimate alone does not
yield a positive lower bound on the topological entropy of $C$.

The codimension in \eqref{codim} is one for $S_\sigma$ and
$k-\ell+1$ for $S_{\sigma,\ell}$. In particular,
suppose $X\in\cR$ and a one-dimensional fastest unstable branch of a
singularity meets $C$ away from the singularity. Then
$\hl(X|_C)\ge k\lambda$.
\ifincludeTheoremD
In this case Theorem~\ref{main} below
also gives a regular ergodic measure satisfying Pesin's entropy formula.
\fi

At first glance this may seem somewhat counterintuitive,
since a section of smaller dimension may give a better lower bound
on the entropy. Let us consider the extreme case $\ell=1$ at a
singularity $\sigma$. In this case $S_{\sigma,1}$ consists of two
points, and \eqref{codim} gives $\hl(X|_C)\ge k\lambda$ as soon as
one of the two fastest unstable branches meets $C$.

To understand this, observe that each such branch $\Gamma$ consists
of a single orbit. Hence $\Gamma\cap C\ne\varnothing$ implies
$\Gamma\subset C$. For $C^1$ generic vector fields this
implies that $C$ is Lyapunov stable, and thus the unstable manifold of every criticial element in $C$ is entirely contained in $C$. Indeed, by upper semicontinuity
of the class and a standard Baire argument, the inclusion
$\Gamma_Y\subset C_Y(\sigma_Y)$ persists under perturbations.
If $C$ were not Lyapunov stable, by genericity and the connecting
lemma for pseudo-orbits, there would be an open set $V$ with
$\overline V\cap C=\varnothing$ and orbit segments starting
arbitrarily close to a given point $x\in\Gamma$ and ending in $V$.
By the connecting lemma one can then perturb the vector field
so that $\Gamma_Y$ meets $V$, contradicting upper semicontinuity
of the class. See \cite[Lemmas 3.4, 3.9 and 3.13--3.15]{GY}
for similar arguments.

Consequently, $W^u(\sigma)\subset C$ and $\du(C)=k-1$.
Thus \eqref{basic} already gives the same lower bound
$k\lambda$.
\ifincludeTheoremD
In this case Theorem~\ref{main} below also gives
a regular ergodic measure satisfying Pesin's entropy formula.
\fi

Even when $d^u(C)=0$, \eqref{basic} still gives $\hl(X|_C)\ge\lambda$ for $X\in\cR$.
By \cite[Theorem B]{PYY21} the class itself contains a periodic orbit.
Neither isolation nor Lyapunov stability is required here. A nonsingular
hyperbolic chain recurrence class also contains a periodic orbit.
Indeed one can close a return of a recurrent point by hyperbolic
shadowing. The local product structure in a hyperbolic neighborhood
gives stable and unstable intersections in both directions, so the
two orbits are chain related.

Let us comment on the dimension appearing in Theorem~\ref{a}.
For a three-dimensional geometric Lorenz attractor $\Lambda$,
Moreira, Pacifico and Roma\~na Ibarra~\cite{MPR} proved that
$\dim_H\Lambda>2$. An important step in their proof is the construction
of regular Cantor sets of Hausdorff dimension arbitrarily close to
one for the one-dimensional quotient of the Poincar\'e map by the
stable foliation.

In the same example $\dim F=2$, so that $k=1$ and $S_\sigma$
consists of two points. In particular $d^u(\Lambda)=0$, and the term
$1$ in \eqref{basic} accounts for the entire dimension transverse
to the strong stable foliation and the flow.

\subsection{Spectral decomposition for star flows}
We now return to the finiteness question. Applying Theorem~\ref{a}
in the appropriate time direction rules out the zero entropy
alternative of \cite[Theorem A]{PYY23}. This gives the following
answer to the generic version of the finiteness conjecture of
Zhu, Gan and Wen~\cite{ZGW}.

\begin{maincor}\label{star}
A $C^1$ generic star flow has finitely many chain recurrence classes.
Each nontrivial class is an isolated homoclinic class of positive entropy.

On an open dense subset of $\Star$, the number of classes is finite
and locally constant. Locally the classes are the maximal invariant
sets of fixed pairwise disjoint neighborhoods. The nontrivial classes
have pairwise distinct positive entropies and each has a unique
flow-invariant measure of maximal entropy. The entropies and the corresponding measures vary continuously
with the field, the latter in the weak-$*$ topology.
\end{maincor}

The first part of Corollary~\ref{star} proves the generic spectral
decomposition conjecture as formulated in \cite[Conjecture 1]{PYYspec}.
For this part we only use the bound $\hl(X|_C)\ge\lambda$.

Let us explain the relation between the second part and
\cite[Theorem B]{PYYspec}. In \cite{PYYspec}, given $h>0$, on an open dense
subset of star flows with positive entropy, only finitely many
classes have entropy greater than $h$, and each of them carries a
unique measure of maximal entropy. The open dense set may depend
on $h$. Taking $h$ to zero would still allow infinitely many
classes whose entropies tend to zero. In this paper, once finiteness and
local constancy are established, we can choose a single $h>0$
which works for all the nontrivial classes of all nearby vector
fields. We give the details in Section~\ref{proofstar}.

\subsection{Robustly nontrivial singularities}
In the proof of Theorem~\ref{a}, genericity is used to guarantee
that certain intersections with the unstable manifold persist under
perturbations. For the estimate $\hl(X|_C)\ge\lambda$, it suffices
that the class of one singularity remain nontrivial.

Let $C_X(\sigma)$ denote the chain recurrence class of a hyperbolic
singularity $\sigma$. We say that $\sigma$ is \emph{robustly nontrivial}
if $C_Y(\sigma_Y)$ is nontrivial for every $Y$ in a $C^1$ neighborhood
of $X$, where $\sigma_Y$ denotes the continuation of $\sigma$. Put
\begin{equation}\label{pers}
 e_\sigma=\lim_{\delta\downarrow0}
   \inf_{\|Y-X\|_{C^1}<\delta}
        \ub\big(S_{\sigma_Y}\cap C_Y(\sigma_Y)\big).
\end{equation}
Here $\ub$ denotes the upper box dimension. We take the intersection
with the class of $\sigma_Y$ itself. In particular the next result
requires no genericity assumption.

\begin{mt}\label{robust}
If a singular hyperbolic class $C$ contains a robustly nontrivial
singularity $\sigma$, then $\hl(X|_C)\ge\lambda(1+e_\sigma)\ge\lambda$.
In particular every such $C$ contains a periodic orbit.
\end{mt}

Theorem~\ref{robust} applies even when part of the unstable
manifold of $\sigma$ escapes from a neighborhood of the class.
We give the following example in Section~\ref{sec:geometry}.

\begin{prop}\label{prop:geometry}
On every closed four-manifold there are a vector field $X_0$, a
hyperbolic singularity $\sigma$ of stable index two and a $C^1$
neighborhood $\mathcal V$ of $X_0$ with the following properties.
For $Y\in\mathcal V$ the class $C_Y(\sigma_Y)$ is nontrivial,
singular hyperbolic and not Lyapunov stable. Its entropy is bounded
below by a common sectional rate $\lambda_0>0$ and it contains a
periodic orbit. For generic $Y\in\mathcal V$ it is a robustly
isolated homoclinic class. Arbitrarily close to $X_0$ there are fields
for which the two unstable eigenvalues at $\sigma_Y$ are complex.
\end{prop}

Here robust isolation means that in a fixed neighborhood of the class,
the class of the continued singularity is the unique chain recurrence
class contained in said neighborhood for every nearby field. The complex eigenvalues precludes
a persistent splitting off of a one-dimensional strong unstable factor.

\subsection{Structure of the paper and sketch of the proof of Theorem~\ref{a}}
Let us first explain how the additional dimension in \eqref{basic}
arises. Consider the outgoing sphere $S_\sigma$. At the singularity
we have
\[
 F(\sigma)=E^{ws}(\sigma)\oplus E^u(\sigma),\qquad
 \dim E^{ws}(\sigma)=1,\quad\dim E^u(\sigma)=k .
\]
On $S_\sigma$, the velocity and the tangent space of the sphere
span the tangent space of $W^u(\sigma)$. Near $\sigma$ a complementary direction in the center-unstable
cone can be chosen close to $E^{ws}(\sigma)$.

We cover $S_\sigma$ by finitely many small patches. For each patch
we perturb the vector field on a short orbit segment before it
reaches the patch, moving the patch in the missing direction.
Denote the perturbed vector field by $Y_{\mathbf a}$, where
$\mathbf a=(a_1,\ldots,a_N)$. On the $i$th patch we fix all parameters
except $a_i$ and write $q(\mathbf a,\theta)$ for the point with
coordinate $\theta$ on the perturbed sphere. Given a sufficiently
small compact neighborhood $U$ of $C$, consider the pairs
$(a_i,\theta)$ for which $q(\mathbf a,\theta)\in\Inv_{Y_{\mathbf a}}U$.

In Section~\ref{counting} we construct a common cover for orbit
segments of nearby fields that remain close to $C$. Near a singularity, closeness at a
fixed scale does not suffice to project two orbits onto a common
normal section. We therefore record the direction of the vector
field and the logarithm of its norm modulo a large constant. The resulting
cover for time $nT$ has at most $B_T\exp(n(T\hl(X|_C)+1))$ elements.
The loss per unit time tends to zero as $T$ increases.

The main estimate is Lemma~\ref{pair}. For two orbits in the same
element of the cover, denote by $w_j$ the difference of their
projections onto the common normal section at time $jT$, and by
$v_j$ the velocity of a reference orbit. Since the perturbation is in
a contracting direction at $\sigma$, it is important to estimate
$|v_j\wedge w_j|$. For any $0<\alpha<\lambda$ and $T$ large, sectional expansion gives
\[
          |v_j\wedge w_j|\ge e^{\alpha jT}|v_0\wedge w_0|.
\]
Here the two points may correspond to different parameters. Each
return to the support of the perturbation can cancel part of the
displacement obtained up to that time. We arrange that the first
return takes sufficiently long. By then the area has grown enough
to absorb the error at this and all subsequent returns. The choice
of this time is independent of the size of the support.

It follows that each element of the cover has diameter
$O(e^{-\alpha nT})$ in $(a_i,\theta)$. Thus the upper box dimension
of the set of pairs is at most $(T\hl(X|_C)+1)/(\alpha T)$.

{We now show that for some patch $i$ and some choice of the
remaining parameters, the set of pairs $(a_i,\theta)$ has upper
box dimension at least $1+t$, where $0<t<\du(C)$ if $\du(C)>0$
and $t=0$ otherwise.

Suppose first that $t>0$. By \eqref{e.d} and the persistence
property \eqref{persist}, for $X\in\cR$ and every sufficiently
small $\mathbf a$ we have
\[
       \lb(S_{\sigma_{Y_{\mathbf a}}}\cap\Inv_{Y_{\mathbf a}}U)>t.
\]
Passing to upper box dimension and using its stability under
finite unions, we can find at least one patch where the
intersection has upper box dimension greater than $t$.
By finiteness of the cover and Fubini's theorem, we may fix
the patch $i$ and all parameters except $a_i$ and retain the
dimension bound for a positive measure set of $a_i$. A slicing
argument then gives the desired lower bound of $1+t$.
For $t=0$ we use only the persistence of a nonempty intersection
and project onto the parameter axis.

Comparing the two bounds on the dimension of the set of pairs
and letting $T\to\infty$, $\alpha\uparrow\lambda$ and
$t\to\du(C)$, we obtain $\hl(X|_C)\ge\lambda(1+\du(C))$.
For a section of dimension $m$ we vary $k-m$ parameters on
each patch, which explains \eqref{codim}.
}

We recall the necessary facts about chain recurrence and singular
hyperbolicity in Section~\ref{pre}. The proofs of Theorems~\ref{a}
and~\ref{robust} and of Corollary~\ref{star} are completed in
Section~\ref{motion}.
\ifincludeTheoremD
In Section~\ref{stopsec} we prove
Theorem~\ref{main} by allowing the stopping time in the covering
argument to depend on the orbit.
\fi
Section~\ref{sec:geometry} is
devoted to the proof of Proposition~\ref{prop:geometry}.

\section*{AI Statement}
An earlier version of Theorem~\ref{a}, with an entropy lower
bound in terms of $\lambda d^{cu}(C)$, was obtained in our unpublished
manuscript~\cite{LYYZ26} without the assistance of artificial
intelligence. Under the authors' mathematical guidance,
ChatGPT 6.3 Astra developed the argument that improves the
lower bound to $\lambda(1+d^u(C))$ in Theorem~\ref{a}.
The four-dimensional example in
Proposition~\ref{prop:geometry} was constructed by the authors without AI assistance.

ChatGPT was also used in the preparation of the initial draft
and in identifying potential gaps in the arguments. The authors
have independently verified all the arguments and rewritten
all the proofs. They take full responsibility for the entire
content of the paper.

\section{Preliminaries}\label{pre}

\subsection{Chain recurrence and isolation}

We write $f_t^X=f_t$ when we need to specify the vector field.
Given $\eps,L>0$, an $(\eps,L)$-chain from $x$ to $y$ consists of
points $x=x^0,\ldots,x^l=y$, $l\ge1$, and times $t_i\ge L$ such that
\[
 d(f_{t_i}^X(x^i),x^{i+1})<\eps,\qquad 0\le i<l.
\]
We write $x\dashv_X y$ if such chains exist for all $\eps,L>0$.
Recall that $x\dashv_X y$ if and only if $y\dashv_{-X}x$.

The \emph{chain recurrent set} of $X$ is defined by
$\CR(X)=\{x:x\dashv_X x\}$. Two points $x,y\in\CR(X)$ belong
to the same \emph{chain recurrence class} if $x\dashv_X y$ and
$y\dashv_X x$. Every chain recurrence class is compact, invariant
and chain transitive. We denote by $C_X(\gamma)$ the chain
recurrence class containing a critical element $\gamma$.

A class $C$ is \emph{isolated} if $\Inv_X U=C$ for some compact
neighborhood $U$ of $C$. The last assertion of Theorem~\ref{a}
follows immediately from \eqref{e.d}.

We recall the following two well-known properties of chain recurrence classes.
\begin{lem}\label{lem:closed}
The relation $x\dashv_X y$ is closed in $(X,x,y)$. In particular,
for every hyperbolic critical element $\gamma$, the map
$Y\mapsto C_Y(\gamma_Y)$ is upper semicontinuous.
\end{lem}

\begin{lem}\label{lem:exit}
Let $\sigma$ be a hyperbolic singularity whose chain recurrence
class $C$ is nontrivial. Then
\[
 W^u_{\rm loc}(\sigma)\cap C\setminus\{\sigma\}\ne\varnothing,
 \qquad
 W^s_{\rm loc}(\sigma)\cap C\setminus\{\sigma\}\ne\varnothing.
\]
\end{lem}

\subsection{Sectional expansion and Lyapunov exponents}
Let $C$ be a nontrivial singular hyperbolic chain recurrence class
of $X$. Recall that domination of the splitting $\Es\oplus F$
means that for some $C_0,\lambda_0>0$,
\[
 \|Df_t|_{\Es(x)}\|\,\|Df_{-t}|_{F(f_tx)}\|\le C_0e^{-\lambda_0t}
 \qquad(x\in C,\ t\ge0).
\]
Recall also that \eqref{sectional} implies expansion in every dimension
$j\ge2$ in $F$, as in \cite[Definition 1]{PYY21}. Indeed, if
$s_1\le\cdots\le s_{k+1}$ are the singular values of $Df_t|_F$, then
\[
 \prod_{i=1}^j s_i\ge(s_1s_2)^{j/2}\ge(ce^{\lambda t})^{j/2}
 \qquad (2\le j\le k+1).
\]
We recall the following well-known properties of singular hyperbolic
classes (see, for instance, \cite{SGW} and \cite[Lemma 2.13 and Proposition 2.14]{PYYduke}
for the case of attractors).

\ifincludeTheoremD
\else
We call a probability measure \emph{regular} if it gives zero mass
to the singularities.
\fi
At every regular point $x\in C$ we have $X(x)\in F(x)$. Moreover,
for every regular ergodic measure $\mu$ supported on $C$, the
Lyapunov exponents along $F$, counted with multiplicity, are
\[
  0,\chi_1(\mu),\ldots,\chi_k(\mu),\qquad
  \lambda\le\chi_1(\mu)\le\cdots\le\chi_k(\mu).
\]

\begin{lem}\label{lem:sigma}
Every singularity $\sigma$ in a nontrivial singular hyperbolic
chain recurrence class is Lorenz-like. More precisely,
\[
 E^s(\sigma)=\Ess(\sigma)\oplus\Ews(\sigma),\qquad
 \Fcu(\sigma)=\Ews(\sigma)\oplus\Eu(\sigma),
\]
where $\dim\Ews(\sigma)=1$. In particular, $\dim\Eu(\sigma)=k$.
\end{lem}

\subsection{The transverse sets}
For a nonempty totally bounded set $K$ in a metric space,
denote by $N(r,K)$ the least number of open
balls of radius $r$ covering $K$, with centers in the ambient space.
We use
\[
 \lb K=\liminf_{r\downarrow0}\frac{\log N(r,K)}{-\log r},
 \qquad
 \ub K=\limsup_{r\downarrow0}\frac{\log N(r,K)}{-\log r}.
\]
Both dimensions can be computed using dyadic radii and are invariant
under bi-Lipschitz maps. In particular, changing the Riemannian
metric does not affect these dimensions and only changes the
constant $c$ in \eqref{sectional}.

Let us describe the outgoing spheres used in Theorem~\ref{a}.
Use an adapted Euclidean coordinate $u$ on the unstable space so that
$\langle Bu,u\rangle\ge b_0|u|^2$ for $B=DX(\sigma)|_{E^u}$ and some
$b_0>0$. 
%Such a metric is obtained by integrating the pullbacks of an inner product under $e^{-Bt}$ over $t\ge0$. 
The same strict radial growth
holds, with a smaller constant, on the local unstable graph in these
coordinates, also for nearby fields centered at their continued zeros.
The same argument applies on every fast unstable graph, using the
adapted inner product on its fast subspace. The graphs over $|u|=r$
give the outgoing spheres. For the full unstable graph these spheres
meet the class by Lemma~\ref{lem:exit} and invariance.

\section{Using perturbations to create transverse dimension}\label{exits}

Let $C$ be a nontrivial singular hyperbolic chain recurrence class
of $X$ containing a singularity $\sigma$. Let us first explain how
one might obtain the estimate $\hl(X|_C)\ge\lambda$ for $C^1$
generic $X$.

When $C$ is Lyapunov stable, given any neighborhood of $C$ we can
take a disk tangent to the center-unstable cone all of whose positive
iterates stay in this neighborhood. One can then use the volume
growth of the disk to estimate the entropy, as in
\cite[Theorem~C]{PYY21}. For a general class we do not even know
whether $C$ contains a curve transverse to the flow. On the outgoing
sphere $S_\sigma$ at a singularity $\sigma$, Lemma~\ref{lem:exit} gives us a point of $C$.
The question then is what to do with a single point.

Fix a small compact neighborhood $U$ of $C$. A Baire argument shows that for generic
$X$ and \emph{every} $Y$ sufficiently close to $X$,
\[
                  S_{\sigma_Y}\cap\Inv_Y U\ne\varnothing .
\]
Thus we have at least one point \emph{for each perturbation}.
This suggests using the parameter of the perturbation to supply
the transverse dimension we lack.

To see how this might work, take a one-parameter family $Y_a$ of
nearby fields, $a\in I$, and parametrize the outgoing spheres by
$Q(a,\theta)$. The set
\begin{equation}\label{ideaS}
       S=\{(a,\theta):Q(a,\theta)\in\Inv_{Y_a} U\}
\end{equation}
projects onto the whole interval $I$. Thus $\ub S\ge1$, even
if each sphere contributes just one point. We need no continuous
choice of an intersection point as a function of $a$. More generally, if each fiber has upper box
dimension at least $t$, then slicing gives $\ub S\ge1+t$. 

Note that for the moment this dimension only exists in the parameter space, and even the unperturbed family $Y_a=X$ would provide this
extra dimension. The goal is to make it contribute
to the entropy of $X|_C$. For this purpose we need a change of parameter to give a
displacement in $M$ which can be detected by sectional expansion.
For instance, moving the sphere along the flow would be of no use,
since projection onto a transverse section would undo the motion.

At each point of $S_\sigma$ the velocity and the tangent space of
the sphere span the tangent space of $W^u(\sigma)$. Recall that
\[
                    F(\sigma)=E^u(\sigma)\oplus E^{ws}(\sigma).
\]
We shall perturb the vector field just before the orbit reaches the
sphere, moving a small patch of the sphere in the missing direction
$E^{ws}(\sigma)$. The patch then sweeps out a $k$-dimensional disk (where $k = \dim F-1$)
which, when combined with the flow direction, is tangent to the
center-unstable cone. Although the direction in which we move the
patch is contracting at $\sigma$, the area it spans with the flow
direction expands.

There are two difficulties with this argument. We can prescribe
the motion on a small patch, whereas the intersection in
\eqref{ideaS} may occur anywhere on the sphere. We address this
in the present section by perturbing finitely many patches
simultaneously and then varying just one of the parameters.
The second difficulty is that the points of the disk follow
\emph{different vector fields}. Each return to the support of the
perturbation may undo part of the initial displacement. We shall
arrange that the first return takes as long as we wish. In
Section~\ref{counting} we show why this suffices to obtain the
entropy estimate.

\subsection{Persistence of the intersection}

We now give the Baire argument for all the outgoing spheres in
Theorem~\ref{a}. The reason for using lower box dimension in
\eqref{e.d} is that a strict lower bound on this dimension gives
a bound on covering numbers at every sufficiently small scale.

\begin{lem}\label{baire}
Let $Y\mapsto K(Y)$ be an upper semicontinuous family of compact
subsets of a fixed compact metric space, possibly empty, on an
open set of vector fields. For $X$ in a residual set, if $K(X)$
is nonempty, then $K(Y)$ is nonempty for all $Y$ sufficiently
close to $X$. Moreover, for every $0<t<\lb K(X)$ we have
$\lb K(Y)>t$ throughout a neighborhood of $X$.
\end{lem}
\begin{proof}
The first part of the statement follows from the fact that semi-continuous functions are, generically, continuous. For the second part, since the covering balls are open,
$N(r,K(Y))$ is also upper semicontinuous. For rational $b>0$ and
$N\ge1$, remove the boundaries of the closed sets
\[
       \bigcap_{n\ge N}\{Y:N(2^{-n},K(Y))\ge2^{bn}\}
\]
and also the boundary of the closed nonemptiness locus. Given
$t<b<\lb K(X)$, the field $X$ belongs to one of these intersections
and hence to its interior. On this interior one has $\lb K(Y)\ge b$.
\end{proof}

Fix a continuation neighborhood of a hyperbolic singularity $\sigma$
and a rank $\ell$ for which the spectral gap in Theorem~\ref{a}
persists. The strong unstable manifold theorem~\cite{HPS} gives
parametrizations $h_Y$ of the outgoing spheres $S_{\sigma_Y,\ell}$
on a fixed compact domain depending
continuously on $Y$ in the $C^1$ topology. For a compact neighborhood
$U$ apply Lemma~\ref{baire} to
\[
                         K_U(Y)=h_Y^{-1}(\Inv_Y U),
\]
which has closed graph.

It suffices to use finite unions of closed coordinate balls from
a countable basis for $U$, and countably many continuation charts
for each rank. Indeed, the space of fields with a marked hyperbolic
singularity is second countable. The exceptional sets in these
charts are meagre in the field space. Intersect the resulting
residual set with its image under $X\mapsto-X$ to obtain $\cR$.

Consequently, if $X\in\cR$, $\Sigma\in\mathcal T(C)$ and $U$ is
any compact neighborhood of $C$, then for $0<t<d(\Sigma,C)$, or
$t=0$ if $d(\Sigma,C)=0$, we have for all $Y$ sufficiently close
to $X$,
\begin{equation}\label{persist}
 \begin{gathered}
       \Sigma_Y\cap\Inv_Y U\ne\varnothing,\\
       \lb(\Sigma_Y\cap\Inv_Y U)>t\qquad\text{if }t>0 .
 \end{gathered}
\end{equation}
Indeed, take $U'$ from the countable family with
$C\subset\operatorname{int}U'\subset U'\subset\operatorname{int}U$
and use $d(\Sigma,C)\le\lb(\Sigma\cap\Inv_X U')$. Flow transport
between outgoing spheres preserves membership in $\Inv_Y U$ and
is bi-Lipschitz.

Let us explain the role of the two box dimensions in our
argument. For $t>0$, the Baire argument above gives
\[
             \lb(\Sigma_Y\cap\Inv_Y U)>t
\]
for every $Y$ sufficiently close to $X$. We immediately
weaken this estimate to
\[
             \ub(\Sigma_Y\cap\Inv_Y U)>t.
\]
Indeed, we shall cover $\Sigma_Y$ by finitely many small
patches. By the stability of upper box dimension under finite
unions, at least one of these patches still meets $\Inv_Y U$
in a set of upper box dimension greater than $t$. This would
no longer be true if we worked with lower box dimension.

Although the choice of the patch may depend on $Y$, we shall
use Fubini's theorem to find a single patch for which the above
estimate holds on a set of parameters of positive Lebesgue
measure. A slicing argument will then give
\[
                        \ub S\ge q+t,
\]
where $q=k-\dim\Sigma$ is the number of parameters used to
move the patch and $S$ is the corresponding set of pairs
as in \eqref{ideaS}.

In particular, for Theorem~\ref{robust} we can start directly
with the estimate on the upper box dimension. In this case take $\Sigma=S_\sigma$ and any $0<t<e_\sigma$, or
$t=0$ if $e_\sigma=0$. By Lemma~\ref{lem:closed},
$C_Y(\sigma_Y)\subset\Inv_Y U$ for all nearby $Y$. Robust
nontriviality, Lemma~\ref{lem:exit} and \eqref{pers} give the
desired nonemptiness and upper box dimension bound directly.

\subsection{Obtain extra dimensions via perturbations}

Fix $\Sigma=S_{\sigma,\ell}$ and $t$ as above, and write
\[
                          q=k-\dim\Sigma .
\]
For the full outgoing sphere we have seen why one parameter
suffices. On the sphere of a fast unstable manifold of rank
$\ell<k$, in addition to the weak stable direction, we can also move in the $k-\ell$ unstable directions
outside the fast manifold. This gives $q=k-\ell+1$ parameters.

Our goal is to obtain, on some patch, a set
of pairs $(a,\theta)$ as in \eqref{ideaS}, with
$\theta$ a local coordinate on the patch and $a\in\R^q$, such that
\begin{equation}\label{lowerS}
                            \ub S\ge q+t .
\end{equation}
We must make sure that the $q$ new directions remain independent
of the $\dim\Sigma$ old ones after projection along the flow.

% Let $E_f$ be the fast unstable space of rank $\ell$ at $\sigma$.
% Choose a linear map $E:\R^q\to F(\sigma)$ such that
% \[
%              F(\sigma)=E_f\oplus E\R^q.
% \]
% We regard the
% columns of $E$ as constant vector fields in a fixed chart
% about $\sigma$.

% Extend $\Es\oplus F$ to a neighborhood of $C$ and denote by
% $\cC_\zeta$ the center-unstable cone field of width $\zeta$.
% We call a plane \emph{admissible} if it is contained in this cone.
% By the above discussion, for any $\zeta>0$, taking $\Sigma$
% sufficiently small we have
% \begin{equation}\label{frame}
%        \R Y(y)\oplus T_y\Sigma_Y\oplus E\R^q
%                          \subset\cC_\zeta(y)
% \end{equation}
% for every nearby $Y$ and every $y\in\Sigma_Y$, with the resulting
% $(k+1)$-plane strictly inside the cone.

% We parametrize the fast unstable manifold so that displacements
% in the directions of $E$ leave the graph coordinate unchanged.
% More precisely, let $L$ be the projection onto $E_f$ along the
% remaining summands and $\Es(\sigma)$, and write $Q_Y$ for the graph
% over $\overline B_{2r}\subset E_f$ satisfying
% \[
%               L(Q_Y(v)-\sigma_Y)=v.
% \]
% In particular, $LE=0$.

Let $E_f$ be the fast unstable space of rank $\ell$ at $\sigma$.
Up to a change of metric at $\sigma$, we may assume that
$\Es(\sigma)\perp F(\sigma)$ and $E^{ws}(\sigma)\perp E^u(\sigma)$.

Take an orthonormal basis $e_1,\ldots,e_q$ of the orthogonal
complement of $E_f$ in $F(\sigma)$ and put, for $a\in \mathbb R^q,$
\[
                   Ea=\sum_{j=1}^q a_je_j.
\]
We regard the $e_j$ as constant vector fields in a fixed
chart about $\sigma$.

Denote by $L$ the orthogonal projection onto $E_f$ and
parametrize the local fast unstable manifold of $\sigma_Y$ by
a graph $Q_Y$ over $\overline B_{2r}\subset E_f$. Thus
\[
                 L(Q_Y(v)-\sigma_Y)=v,\qquad LE=0.
\]

Fix a compact neighborhood $U$ of $C$. Take $A=\{v:|v|=r\}$ in
the adapted norm of Section~\ref{pre}, so that $\Sigma_Y=Q_Y(A)$.
Putting
\[
                       K_Y=A\cap Q_Y^{-1}(\Inv_Y U),
\]
we obtain from \eqref{persist} that for every nearby $Y$,
\begin{equation}\label{ann}
              K_Y\ne\varnothing,\qquad
              \ub K_Y>t\quad\text{if }t>0 .
\end{equation}
\subsection{Moving a patch by perturbing the past}

In view of \eqref{ann} we may start with a smooth field $Y$
arbitrarily close to $X$. Fix $u\in A$ and put $y=Q_Y(u)$.
To move $y$ to $y+Ea$ we perturb the field just before the
orbit reaches $y$.

By the choice of $E$ we may take a small affine cross section $D$
through $y$ with $E\R^q\subset T_yD$. In the flow box
$(s,x)\mapsto f_s^Y(x)$, $-2\tau\le s\le0$, $x\in D$, replace
the constant vector field $(1,0)$ by
\begin{equation}\label{movefield}
                 \dot s=1,\qquad \dot x=\chi(s)\beta(x)Ea,
\end{equation}
where $\chi\ge0$ is a smooth function supported in $(-2\tau,-\tau)$
with integral one, and $0\le\beta\le1$ is a smooth cutoff supported
in the interior of $D$ and equal to one near $y$. For small $a$
the orbit entering at $(-2\tau,y)$ exits at $(0,y+Ea)$ in exactly
the same time as before.

Write the new field as $Y+Z_u[a]$. The perturbation is linear in
$a$ and satisfies
\begin{equation}\label{cost}
                       \|Z_u[a]\|_{C^0}\le K|a|,
\end{equation}
since the differential of the flow box sends $(0,Ea)$ to
$Df_s^Y(x)Ea$. We may fix $\tau,\chi$ and $K$ in the chart at $\sigma$
before choosing $U$, uniformly for small $r$ and nearby fields.

Now fix any $H>0$. Since $y$ is nonperiodic and its negative
orbit approaches $\sigma_Y$, we can take the box so thin that
$\supp Z_u$ misses all singularities and
\[
             f^Y_{(-\infty,-2\tau]}(y)\cup f^Y_{[-\tau,H+\tau]}(y).
\]
By continuity, for all $z$ near $y$ and $Y'$ near $Y$ we have
\begin{equation}\label{avoid}
      f_s^{Y'}(z)\notin\supp Z_u\quad
      (-\tau_0\le s\le H+\tau_0),\qquad \tau_0=\tau/2 .
\end{equation}
The point is that thinning the box to delay the first return
does not affect \eqref{cost}. We may have to take a smaller
parameter box to keep the perturbation $C^1$-small.

For $s\le-2\tau$ the orbit through $y+Ea$ for the new field
coincides with the orbit through $y$ for $Y$. Thus $y+Ea$ lies
on the perturbed fast unstable manifold of $\sigma_Y$.
Since $LE=0$, its graph coordinate is still $u$.
Hence for all small $a$,
\begin{equation}\label{fixedcoord}
                       Q_{Y+Z_u[a]}(u)=Q_Y(u)+Ea .
\end{equation}

We shall use finitely many such perturbations simultaneously.
The graphs are jointly $C^1$ with respect to the parameters and the graph
coordinate. Indeed, the fields agree near $\sigma_Y$.
It suffices to flow a piece of the common fast unstable germ for
a large fixed time and apply the implicit function theorem to
write the image as a graph over $E_f$.

\subsection{The disk swept out by a patch}

Next we show that the $q$ new directions survive projection along the flow.
Write $Y_a=Y+Z_u[a]$ and, in local coordinates $\theta$ on $A$,
put $b=(a,\theta)$ and $Q(b)=Q_{Y_a}(\theta)$. By \eqref{fixedcoord}
a small patch sweeps out a $k$-dimensional disk with tangent space
$T_y\Sigma_Y\oplus E\R^q$ at $y$. By our choice of $E$ the disk
is transverse to the flow. Its tangent space and the velocity
span a $(k+1)$-plane strictly inside the center-unstable cone.
We call a plane contained in this cone \emph{admissible}.

By \eqref{avoid} all the fields $Y_a$ agree near $y$. Flowing the
disk for a short time gives a $(k+1)$-dimensional disk with
coordinates
\[
                  (s,a,\theta)\longmapsto f_s^Y(Q(a,\theta)).
\]
\emph{Projection along the flow changes only the $s$-coordinate.}
By \eqref{fixedcoord} the coordinate vectors at $y$ are independent
of $H$. Thus, by compactness of $A$ and the mean value theorem,
we have a uniform bi-Lipschitz bound in a fixed finite atlas of
$A$. Only the size of the coordinate box need depend on $H$.

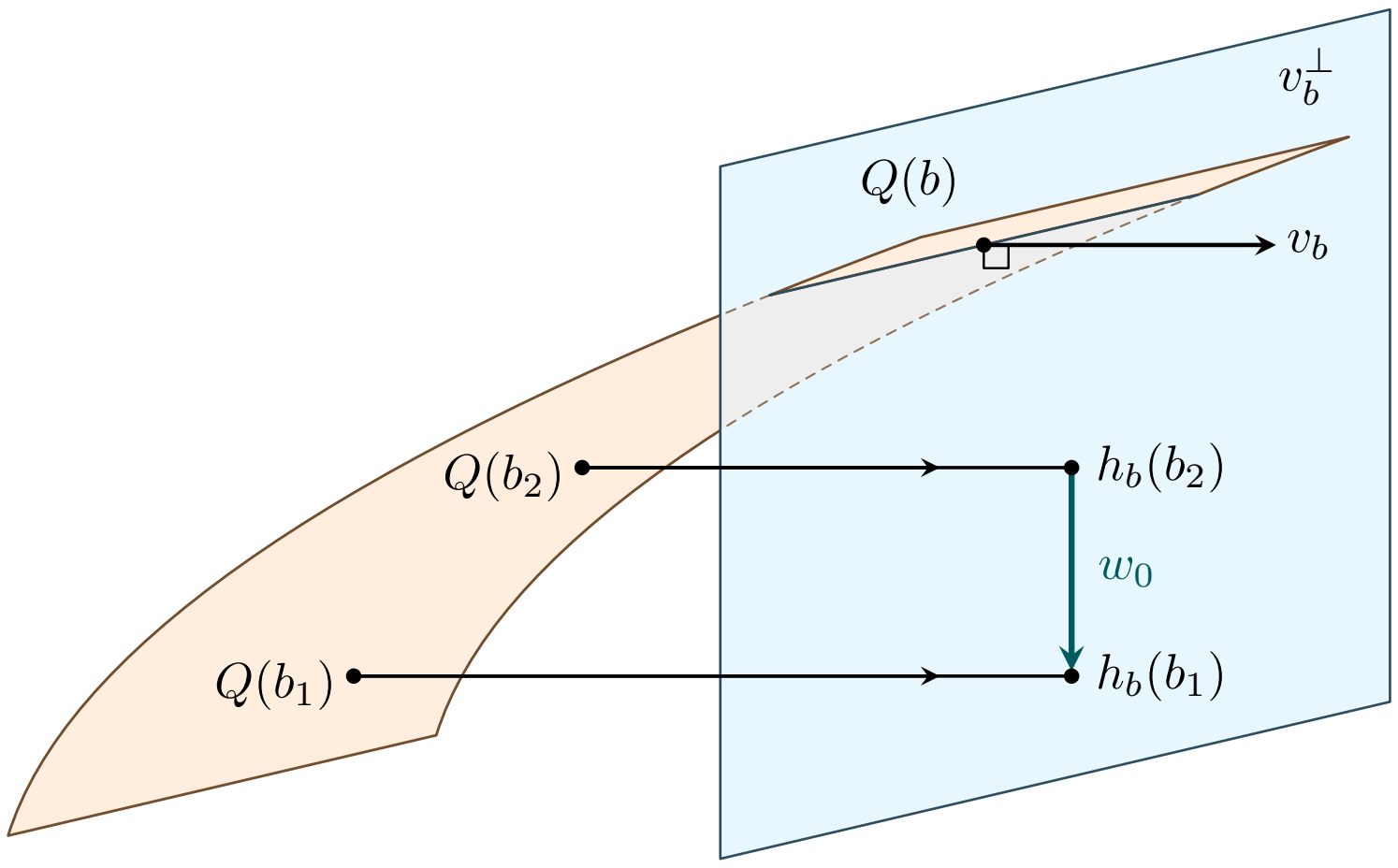
\begin{figure}[!htb]
\centering
\begin{tikzpicture}[x=.97cm,y=.91cm,font=\small,
      line cap=round,line join=round,>=stealth,
      every node/.style={inner sep=1.7pt}]
  \definecolor{secink}{RGB}{44,77,96}
  \definecolor{diskink}{RGB}{113,79,46}
  \definecolor{chordink}{RGB}{0,91,94}
  % Normal section and the two edges of the swept disk.
  \def\normalplane{(-1.92,.61)--(2.96,1.83)--(2.96,-3.55)
                    --(-1.92,-4.77)--cycle}
  \def\lowerdisk{(-1.56,-.39)
    .. controls (-4.85,-1.79) and (-6.70,-3.19) .. (-7.11,-4.59)
    --(-3.99,-3.81)
    .. controls (-3.58,-2.41) and (-1.73,-1.01) .. (1.56,.39)
    --cycle}
  \path[draw=diskink,fill=orange!13,line width=.54pt] \lowerdisk;
  \path[fill=cyan!8] \normalplane;
  \begin{scope}
    \clip \normalplane;
    \path[fill=gray!13] \lowerdisk;
    \foreach \x/\y in {-1.56/-.39,1.56/.39}
      \draw[diskink!80,dash pattern=on 2pt off 1.7pt,shift={(\x,\y)}]
        (0,0) .. controls (-3.29,-1.4) and (-5.14,-2.8) .. (-5.55,-4.2);
  \end{scope}
  \draw[secink,line width=.5pt] \normalplane;
  \path[draw=diskink,fill=orange!13,line width=.54pt]
      (-1.56,-.39) .. controls (-1.21,-.24) and (-.84,-.09)
      .. (-.46,.06) -- (2.66,.84)
      .. controls (2.28,.69) and (1.91,.54) .. (1.56,.39) --cycle;
  \draw[secink,line width=.48pt] (-1.56,-.39) -- (1.56,.39);
  % The reference orbit.
  \draw[line width=.46pt] (0,0)--(0,-.18)--(.18,-.18)--(.18,0);
  \draw[->,line width=.85pt] (0,0) -- (2.13,0) node[right] {$v_b$};
  \fill (0,0) circle (1.55pt);
  \node at (-.54,.49) {$Q(b)$};
  \node at (2.36,1.31) {$v_b^\perp$};
  % Short flights along the two orbits.
  \foreach \j/\tpar in {2/1.89,1/3.51}{
    \pgfmathsetmacro{\yord}{.16-\tpar}
    \pgfmathsetmacro{\xord}{.64-2.35*\tpar+12/49*\tpar*\tpar}
    \coordinate (q\j) at (\xord,\yord);
    \coordinate (h\j) at (.64,\yord);
    \draw[line width=.67pt] (q\j) -- (h\j);
    \draw[->,line width=.67pt] (q\j) -- (-.32,\yord);
    \fill (q\j) circle (1.55pt) node[left=1.65pt,yshift=-1.8pt] {$Q(b_{\j})$};
    \node[right=3pt] at (h\j) {$h_b(b_{\j})$};
  }
  \draw[->,line width=1.2pt,chordink,shorten >=1pt]
     (h2) -- node[right=3pt] {$w_0$} (h1);
  \foreach \j in {1,2} \fill (h\j) circle (1.55pt);
\end{tikzpicture}
\caption{Projection along the flow onto the normal section at
$Q(b)$ takes $(0,b_j)$ to $(s_j,b_j)$, $j=1,2$.}
\label{fig:chord}
\end{figure}

Fix $b$ and write $v_b=Y_a(Q(b))$. Denote by $h_b(b')\in v_b^\perp$
the projection of $Q(b')$ onto the normal section at $Q(b)$ in
exponential coordinates. The reference point $b$ need not be
either of the two points we compare (see Figure~\ref{fig:chord}).

\begin{samepage}
For $b_1\ne b_2$ put $w_0=h_b(b_1)-h_b(b_2)$. We have
\begin{equation}\label{entrance}
 \begin{gathered}
       \R v_b+\R w_0\ \text{is an admissible two-plane},\\
       |w_0|\ge\gamma|b_1-b_2|,\qquad
       |v_b\wedge w_0|\ge c_*|b_1-b_2|,\qquad c_*=v_*\gamma .
 \end{gathered}
\end{equation}
Indeed, the projected points have coordinates $(s_1,b_1)$ and
$(s_2,b_2)$, so the first inequality follows from the bi-Lipschitz bound.
The second follows from $w_0\perp v_b$ and a lower bound $v_*>0$
on the initial speeds. Since $w_0$ is a chord of the $(k+1)$-disk
in exponential coordinates, its direction is uniformly close to
the tangent space at $Q(b)$, giving admissibility. By shrinking
the patch and parameter box we can also take the ratio of initial
speeds less than two and $|s_j|<\rho$ for any prescribed $\rho>0$.

\end{samepage}
In particular, for $b_j=(a_j,\theta_j)$,
\[
        \|Y_{a_1}-Y_{a_2}\|_{C^0}
        \le K|a_1-a_2|\le (K/c_*)|v_b\wedge w_0|.
\]
The constant $K/c_*$ is independent of $H$. In Section~\ref{counting}
we shall see that, as long as both orbits stay close to the reference
orbit in $U$ at the scale of the flow speed, the area grows exponentially
up to the first return while the left hand side stays fixed.

The intersection in \eqref{ann} could lies outside the patch
we have moved. Cover $A$ by the relative interiors of
finitely many such compact patches $A_i$ centered at $u_i$ and put
\[
                 Y_{\mathbf a}=Y+\sum_i Z_{u_i}[a_i].
\]
On $A_i$ fix all parameters except $a_i=a$ and write
$Y_a=Y_{\mathbf a}$. We used \eqref{fixedcoord} only at $u_i$ with
the other parameters zero. Since we can take the bounds strict
on each patch, joint $C^1$ dependence gives the same estimates on
every slice of a small product of nondegenerate closed boxes
$\prod_i I_i$ about zero. The supports may overlap, since on this
slice $Y_a-Y_{a'}=Z_{u_i}[a-a']$ and only returns to $\supp Z_{u_i}$
matter.

\subsection{Finding a patch with the required dimension}

By \eqref{ann} and stability of upper box dimension under
finite unions, for each $\mathbf a$ some $K_{Y_{\mathbf a}}\cap A_i$
is nonempty and has upper box dimension at least $t$. The index
$i$ may depend on $\mathbf a$, but we only need one patch for a
positive measure set of parameters.

Indeed, for each $i$ the set of such parameters is Borel by the
closed graph property and the dyadic formula for upper box
dimension. Choose $i$ for which this set has positive measure.
By Fubini we can fix the other parameters so that the same holds
on a set of positive measure in $I_i$. Writing $a=a_i$, put
\begin{equation}\label{patchS}
       S=\{(a,\theta)\in I_i\times A_i:
                            Q(a,\theta)\in\Inv_{Y_a}U\}.
\end{equation}
This set is compact and $S_a=K_{Y_{\mathbf a}}\cap A_i$ in patch
coordinates. For $t=0$ projection onto $I_i$ gives \eqref{lowerS}
immediately. For $t>0$ we use the following observation.

\begin{lem}\label{slice}
If $S_a$ is nonempty and $\ub S_a\ge t$ on a set of positive
Lebesgue measure in $I_i$, then $\ub S\ge q+t$.
\end{lem}
\begin{proof}
A ball of radius $r$ meets fibers over a set of Lebesgue measure at most
$C_qr^q$. Thus, putting $N(r,\varnothing)=0$,
\[
                   \int_{I_i} N(r,S_a)\,da\le C_qr^q N(r,S).
\]
Chooses $s<t$ with $\ub S<q+s$. Multiply by
$r^s$ and sum over $r=2^{-n}$; the choice of $s$ implies that the right hand side is summable,
so $2^{-ns}N(2^{-n},S_a)\to0$ for almost every $a$. It then follows that each nonempty
such fiber satisfies $\ub S_a\le s<t$, a contradiction.
\end{proof}

Thus even a single intersection on the full outgoing sphere (i.e., the case $q=1$ and $t=0$) for
each perturbation would give a set of upper box dimension at least one
on the swept disk. We summarize the construction.

\begin{prop}\label{create}
Let $q=k-\dim\Sigma$. Take $d=d(\Sigma,C)$ for $X\in\cR$ and
$\Sigma\in\mathcal T(C)$, or $d=e_\sigma$ for $\Sigma=S_\sigma$
with $\sigma$ robustly nontrivial. Take $0<t<d$ if $d>0$, and
$t=0$ otherwise.

Given a compact neighborhood $U$ of $C$, a $C^1$ neighborhood
$\mathcal U$ of $X$, a center-unstable cone and a sufficiently small
$\rho>0$, there is a moving patch $Q(a,\theta)$ with
$Y_a\in\mathcal U$ such that the set $S$ in \eqref{patchS} satisfies
\[
                               \ub S\ge q+t .
\]
The vector fields agree near the singularities and satisfy
$\|Y_a-Y_{a'}\|_{C^0}\le K|a-a'|$. Every orbit starting at
$Q(a,\theta)$ under $Y_a$ satisfies \eqref{avoid} for the support
of the varying perturbation. The velocity and tangent space
of the swept disk span an admissible $(k+1)$-plane. The initial
speeds are at least $v_*$ with ratio at most two, the projection
times have absolute value less than $\rho$, and \eqref{entrance}
holds for every projected chord.

The constants $K,\tau_0$ can be fixed before $U,\mathcal U$ and
$\rho$. We can prescribe any delay $H$ in \eqref{avoid} after
fixing $\gamma,v_*,c_*$. The patch and parameter box may depend
on $H$.
\end{prop}

\section{An entropy bound for a family of vector fields}\label{counting}

Let us return to the set $S$ in \eqref{patchS}. We know that
$\ub S\ge q+t$. The next goal is to give an
upper bound on $\ub S$ by the entropy of $X|_C$.

Recall the usual argument for a local unstable disk. If two points
of the disk belong to the same Bowen ball of length $NT$, their
initial distance must be exponentially small in $NT$. In this way
a cover by Bowen balls gives a cover of the disk at an exponentially
small scale.

In our case even the two points in Figure~\ref{fig:chord} may
follow different vector fields. By
\eqref{entrance}, their distance in the parameter space
is bounded by a constant times the area $|v_b\wedge w_0|$. Thus
it suffices to follow the growth of this area as long as the two
orbits stay close. 

The goal of this section is to establish the following proposition.

\begin{prop}\label{count}
Let $0<\alpha<\lambda$. For every sufficiently large integer $T$
and every $\Sigma,t$ as in Proposition~\ref{create}, we can choose
$U$, the moving patch in that proposition and constants $B_T,C_T>0$
so that the set
\[
       S=\{(a,\theta): Q(a,\theta)\in\Inv_{Y_a}U\}
\]
admits, for every integer $N\ge1$, a cover by at most
$B_T\exp(N(T\hl(X|_C)+1))$ sets of diameter at most
$C_T e^{-\alpha NT}$ in $(a,\theta)$. In particular,
\begin{equation}\label{joint}
             q+t\le\ub S\le \frac{T\hl(X|_C)+1}{\alpha T}.
\end{equation}
\end{prop}

We first prove the diameter estimate. This will tell us at what
scale to cover the orbits near a singularity. The proof of Proposition \ref{count} will be postponed to the end of this section.

\subsection{Following a chord on normal sections}\label{normal}

On a patch as in Proposition~\ref{create}, for $b=(a,\theta)\in S$ put
\[
       y_j(b)=f_{jT}^{Y_a}(Q(b)),\qquad j\ge0.
\]
Fix one such orbit as reference and put
\[
 g=f_T^{Y_a},\qquad x_j=y_j(b),\qquad
 v_j=Y_a(x_j),\qquad N_j=v_j^\perp.
\]
We use the normal sections along this orbit for all the points
under consideration. Denote by $M_0$ a common upper bound
on the speeds and by $M_T\ge1$ a bound on $\|Df_{\pm T}^Y\|$ for
$Y$ in a fixed $C^1$ neighborhood of $X$.

Near a singularity the size of a normal section is proportional to
the flow speed (see \cite{Liao,LiaoII,GY,PYYduke,PYYspec}). At
step $j$ we compare $b'=(a',\theta')\in S$ with $b$ whenever
\begin{equation}\label{close}
 d(x_j,y_j(b'))\le\rho |v_j|,\qquad
 |\mathsf T Y_{a'}(y_j(b'))-v_j|\le\rho |v_j|,
\end{equation}
where $\mathsf T$ denotes parallel transport to $x_j$ and $\rho>0$
is small. Project $y_j(b')$ onto the normal section at $x_j$
along its own flow. In exponential coordinates this gives
\[
 f_{\tau_j(b')}^{Y_{a'}}(y_j(b'))=\exp_{x_j}\bar z_j(b'),
 \qquad \bar z_j(b')\in N_j .
\]
The projection is well defined with $|\tau_j(b')|\le3\rho$ and
$|\bar z_j(b')|\le C_1\rho |v_j|$. See for instance \cite{WW}. Take $3\rho<\tau_0$ and $2C_1\rho M_0<1$.
At time zero this is precisely the projection $h_b$ in
Figure~\ref{fig:chord}.

For two such points $b_i=(a_i,\theta_i)$, $i=1,2$, let
\[
        w_j=\bar z_j(b_1)-\bar z_j(b_2),\qquad
        \Delta=|a_1-a_2|.
\]
\ifincludeTheoremD
For Proposition~\ref{count} we could take $b=b_1$. In
Section~\ref{stopsec} we shall subdivide the set of points satisfying
\eqref{close} and keep the same normal sections even on pieces
which do not contain $b$.
\else
For Proposition~\ref{count} we could take $b=b_1$.
\fi

Let $\pi_j$ be orthogonal projection onto $N_j$ and denote the
linear Poincar\'e map along the reference orbit by
\[
                    \Psi_j=\pi_{j+1}Dg(x_j)|_{N_j}.
\]
For a single vector field the error in replacing $w_{j+1}$ by
$\Psi_jw_j$ is small compared with $|w_j|$. Changing the vector
field gives a second error, proportional to the \emph{initial}
difference of the parameters. This error can first occur when
one of the orbits returns to the support of the perturbation.

Geometrically, as long as the orbits under consideration stay
in the same Liao tube, the linear Poincar\'e flow over a fixed
time $T$ is uniformly continuous at the scale of the flow speed,
and the time drift is controlled by the relative distance.
Consequently, the linear Poincar\'e flow governs, to first order,
the evolution of transverse displacements. This accounts for
\ifincludeTheoremD
the term $\xi|w_j|$ in the following lemma and the discussion in Section \ref{ss.6.1}.
\else
the term $\xi|w_j|$ in the following lemma.
\fi

In Section~4.3 we shall ensure that the orbits stay in the same
tube by lifting the flow to a compact extension $\wh M$ which
records both the flow direction and the logarithm of the flow
speed modulo a large constant. With a suitable metric on $\wh M$,
sufficiently small Bowen balls, when restricted to the lifts
of our initial patch, project into Liao tubes.

\begin{lem}\label{onestep}
Fix $T$. Given $\xi>0$, take $\rho$ and the $C^1$ neighborhood of
$X$ sufficiently small. Suppose the delay in \eqref{avoid} is $H=mT$.
Then for every $j\ge0$ and every pair $b_1,b_2\in S$ satisfying
\eqref{close} at steps $j$ and $j+1$ with respect to the same
$b\in S$, we have
\begin{equation}\label{pairrec}
    |w_{j+1}-\Psi_jw_j|\le
    \xi |w_j|+K_T\Delta\,{\bf 1}_{\{j\ge m\}} .
\end{equation}
Here $K_T$ depends only on $T$, the metric, a common $C^1$ bound
on the fields and $K$ in \eqref{cost}.
\end{lem}

\begin{proof}
The flight times between consecutive sections may differ. Let
both orbits travel for the same time, leaving a short piece of
one orbit at the end. Projecting along the chord of this piece
will remove the time difference.

Use exponential coordinates at $x_j$ and $x_{j+1}$, and write
$z_i=\bar z_j(b_i)$, $z'_i=\bar z_{j+1}(b_i)$. In these charts let
$F_i(s,\cdot)$ denote the time-$s$ map of $Y_{a_i}$. Then
\[
        z'_i=F_i(\ell_i,z_i),\qquad
        \ell_i=T+\tau_{j+1}(b_i)-\tau_j(b_i).
\]
See Figure \ref{fig:flight-times}.

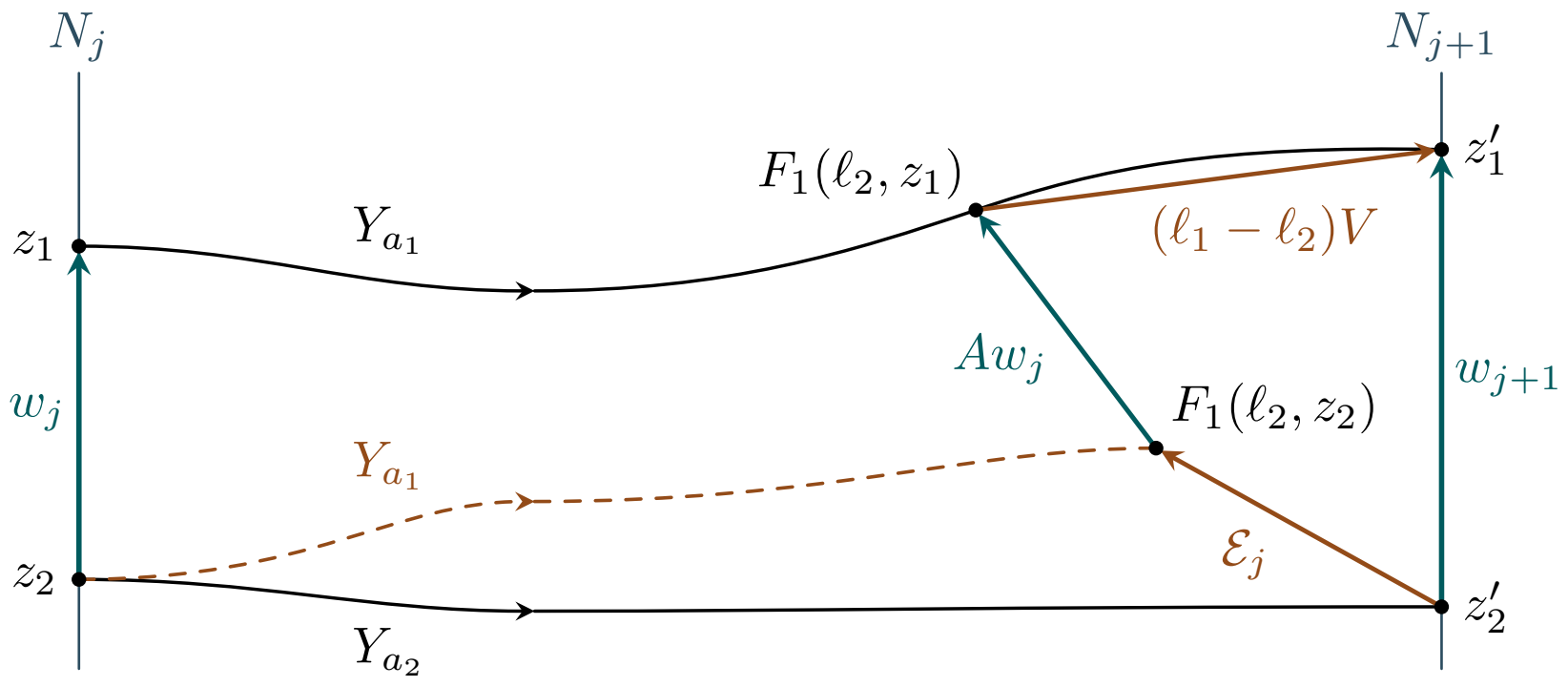
\begin{figure}[!htb]
\centering
\begin{tikzpicture}[x=1cm,y=1cm,font=\small,>=stealth,
       line cap=round,line join=round,every node/.style={inner sep=2pt}]
  \definecolor{normal}{RGB}{44,77,96}
  \definecolor{chord}{RGB}{0,91,94}
  \definecolor{extra}{RGB}{147,75,24}
  \coordinate (x) at (0,2.65);
  \coordinate (y) at (0,.34);
  \coordinate (u) at (9.45,3.32);
  \coordinate (v) at (9.45,.15);
  \coordinate (P) at (6.22,2.90);
  \coordinate (Q) at (7.47,1.25);
  % The sections. All four terminal points are in the same chart.
  \foreach \a/\b in {0/j,9.45/{j+1}}
    \draw[normal,line width=.5pt] (\a,-.28) -- (\a,3.85)
        node[above,normal] {$N_{\b}$};
  % Both solid arcs follow the original flights.
  \draw[->,line width=.65pt] (x) .. controls (1.25,2.65) and
      (1.92,2.34) .. (3.16,2.34);
  \draw[line width=.65pt] (3.16,2.34) .. controls
      (4.5,2.34) and (5.36,2.61) .. (P)
      .. controls (7.10,3.20) and (7.90,3.35) .. (u);
  \draw[->,line width=.65pt] (y) .. controls (1.25,.34) and
      (2.00,.12) .. (3.16,.12);
  \draw[line width=.65pt] (3.16,.12) .. controls (5.14,.12)
      and (6.20,.15) .. (v);
  % The auxiliary flight starts at z_2 but uses the first field.
  \draw[->,dashed,extra,line width=.68pt] (y) .. controls
      (1.60,.34) and (2.19,.88) .. (3.16,.88);
  \draw[dashed,extra,line width=.68pt] (3.16,.88)
      .. controls (5.2,.88) and (6.20,1.25) .. (Q);
  \node at (2.15,2.76) {$Y_{a_1}$};
  \node at (2.15,-.16) {$Y_{a_2}$};
  \node[extra] at (2.15,1.13) {$Y_{a_1}$};
  % Read the three differences from z'_2 to z'_1.
  \draw[->,chord,line width=1.05pt,shorten >=1pt]
      (y) -- node[left] {$w_j$} (x);
  \draw[->,chord,line width=1.05pt,shorten >=1pt]
      (v) -- node[right] {$w_{j+1}$} (u);
  \draw[->,extra,line width=.9pt,shorten >=1pt]
      (v) -- node[below left,pos=.56] {$\mathcal E_j$} (Q);
  \draw[->,chord,line width=.94pt,shorten >=1pt]
      (Q) -- node[below left,pos=.53] {$Aw_j$} (P);
  \draw[->,extra,line width=.85pt,shorten >=1pt]
      (P) -- node[below=4pt,pos=.62] {$(\ell_1-\ell_2)V$} (u);
  \foreach \a/\b in {x/1,y/2}
      \fill (\a) circle (1.45pt) node[left=2pt] {$z_{\b}$};
  \foreach \a/\b in {u/1,v/2}
      \fill (\a) circle (1.45pt) node[right=2pt] {$z'_{\b}$};
  \fill (P) circle (1.45pt) node[above left] {$F_1(\ell_2,z_1)$};
  \fill (Q) circle (1.45pt) node[above right=1pt] {$F_1(\ell_2,z_2)$};
\end{tikzpicture}
\caption{The dashed orbit follows $Y_{a_1}$ from $z_2$ for time
$\ell_2$. Projection along $V$ removes the chord joining
$F_1(\ell_2,z_1)$ to $z'_1$. Here $\ell_1>\ell_2$.}
\label{fig:flight-times}
\end{figure}

Using the second flight time and the first vector field, we obtain
\begin{align*}
 w_{j+1}
 &= F_1(\ell_2,z_1)-F_1(\ell_2,z_2)\\
 &\quad + F_1(\ell_1,z_1)-F_1(\ell_2,z_1)+\mathcal E_j,\\
 \mathcal E_j&=F_1(\ell_2,z_2)-F_2(\ell_2,z_2).
\end{align*}
For $j<m$ the second orbit avoids the support throughout the
flight, since both $jT+\tau_j(b_2)$ and $(j+1)T+\tau_{j+1}(b_2)$
belong to the interval in \eqref{avoid}. Hence $\mathcal E_j=0$.
In general $|\mathcal E_j|\le C_T K\Delta$ by \eqref{cost} and
Gronwall's inequality.

The first difference is $A w_j$, where $A$ is the average of
$D_zF_1(\ell_2,\cdot)$ along the chord from $z_2$ to $z_1$.
For fixed $T$ we can make $\|A-Dg(x_j)\|$ arbitrarily small by
$C^1$ continuity, since $|\ell_2-T|\le6\rho$. Here it is essential
to take the difference before linearizing. Both points can be much
farther from the reference point than they are from each other.

The remaining difference is $(\ell_1-\ell_2)V$, where $V$ is the
average velocity along the short orbit segment between the two
times, or the terminal velocity if they coincide. In the terminal
chart, writing $v=v_{j+1}$, we have
\[
                            V=v+O(\rho)|v|.
\]
Indeed, by \eqref{close} the velocity at $z'_1$ satisfies this
estimate, and the segment has length at most $12\rho$ in time.
The uniform $C^1$ bound gives the same estimate throughout.

Let $\Pi$ be the projection onto $N_{j+1}$ parallel to $V$.
Then $\|\Pi-\pi_{j+1}\|=O(\rho)$, even when $|v|$ is very small.
As $w_{j+1}\in N_{j+1}$, we get
\[
                 w_{j+1}=\Pi A w_j+\Pi\mathcal E_j .
\]
Taking $\|(\Pi A)|_{N_j}-\Psi_j\|<\xi$ and $\|\Pi\|\le2$ proves
\eqref{pairrec}.
\end{proof}

\subsection{It suffices to delay the first return}

The term $K_T\Delta$ in \eqref{pairrec} need not be small compared
with $|w_0|$. It can even happen that the perturbation moves the
outgoing sphere almost in a contracting direction. %Why, then, should waiting before the first return help?
%Below we show that delaying the first return suffices to

Recall that for the full outgoing sphere we have moved the sphere
in the weak stable direction at the singularity. Even while the
displacement is contracting, the area it spans with the flow
direction is expanding. Put
\[
                         W_j=v_j\wedge w_j .
\]
Then we have %Projection onto $N_{j+1}$ removes a multiple of $v_{j+1}$, so
\begin{equation}\label{areaid}
 v_{j+1}\wedge\Psi_jw_j=(\wedge^2Dg(x_j))W_j .
\end{equation}
Note that the flow speed is uniformly bounded from above by $M_0$. Thus, if the area has grown by a factor $R^j$, then \eqref{entrance}
gives
\[
             M_0|w_j|\ge |W_j|\ge R^j|W_0|\ge c_*R^j\Delta.
\]
Thus, once $j$ is large, even a return which cancels as much of
the displacement as allowed by \eqref{pairrec} gives only a small
relative error. We use this observation inductively.

Fix $0<\alpha<\lambda$ where $\lambda$ is a sectional expansion rate, put $R=e^{\alpha T}$ and choose $T$ so
large that the domination ratio at time $T$ is less than $1/4$
and $ce^{\lambda T}>4R$ in \eqref{sectional}. Fix a sufficiently
narrow center-unstable cone field. By domination $Dg$ maps this cone
strictly into itself. By sectional expansion there is
$\eta>0$ such that, if $W$ represents an admissible two-plane
and a simple bivector $W'$ satisfies
\begin{equation}\label{cone}
                  |W'-(\wedge^2Dg)W|\le\eta|W|,
\end{equation}
then $W'$ represents an admissible two-plane and $|W'|\ge R|W|$.
Both assertions hold uniformly near $C$ for $Y_a$ close to $X$
by compactness. %using unit simple bivectors for the second one.

Recall that $M_T\ge1$ is a bound on $\|Df_{\pm T}^Y\|$ for
$Y$ in a fixed $C^1$ neighborhood of $X$.
\begin{lem}\label{pair}
Take $u>0$ with $M_Tu<\min\{\eta,1/4\}$, and use $\xi=u/2$
in Lemma~\ref{onestep}. Choose the delay $H=mT$ in \eqref{avoid}
with $m$ large enough that
\begin{equation}\label{wait}
                      K_T M_0\le (u/2)c_*R^m.
\end{equation}
Then the following holds for every integer $N\ge1$. Suppose that
two distinct points $b_1,b_2\in S$ satisfy \eqref{close} with
respect to the same $b\in S$ at every step $0\le j\le N$.
For each such $j$ the plane spanned by $v_j,w_j$ is admissible and
\begin{equation}\label{area}
          |v_j\wedge w_j|\ge R^j|v_0\wedge w_0|,
                  \qquad 0\le j\le N.
\end{equation}
Moreover, $|w_{j+1}-\Psi_j w_j|\le u|w_j|$ for $0\le j<N$.
\end{lem}

\begin{proof}
The initial plane is admissible by \eqref{entrance}. Suppose the
assertions on the plane and the area hold up to time $jT$ for some
$0\le j<N$.
If $j<m$, the last term in \eqref{pairrec} vanishes. If $j\ge m$,
the estimate preceding the lemma gives
\[
         K_T\Delta\le \frac{K_T M_0}{c_* R^j}|w_j|
                       \le (u/2)|w_j|.
\]
In either case $|w_{j+1}-\Psi_jw_j|\le u|w_j|$. By \eqref{areaid},
\[
 |W_{j+1}-(\wedge^2Dg(x_j))W_j|
       \le u|v_{j+1}|\,|w_j|\le uM_T |W_j|,
\]
where we used $v_{j+1}=Dg(x_j)v_j$ and $w_j\perp v_j$.
We conclude by \eqref{cone}.
\end{proof}

No restriction on the time between successive returns is needed.
Recall that the initial area controls the distance between the
two points by \eqref{entrance}. Thus for every $N\ge1$ and every
pair as in Lemma~\ref{pair}, \eqref{area} and $|w_N|\le1$ give
\begin{equation}\label{diameter}
    c_*|b_1-b_2|\le |W_0|\le R^{-N}|W_N|\le M_0R^{-N}.
\end{equation}

\subsection{A common cover at the scale of the flow speed}

For each $N\ge1$ it remains to cover $S$ by sets on which
\eqref{close} holds at every step $0\le j\le N$.
Away from the singularities ordinary Bowen balls of small radius
will do. Near a singularity two points in the same Bowen ball
can be much farther apart than the size of a normal section at
either point.

In the countable partition of Shi, Yang and Yang~\cite{SYY},
points near a singularity are first separated according to the
logarithm of the flow speed. See also \cite{LYYZ} for a related
construction using the different rates of contraction and
expansion. Here we can use a compact extension of the flow.
There are two observations behind the construction.

First, in a chart near a hyperbolic singularity the map
$x\mapsto X(x)$ is a local diffeomorphism. Thus if the directions
of two velocities are close and the ratio of their lengths is
close to one, then the distance between the points is small compared
with the flow speed. This suggests lifting the flow to the oriented
Grassmannian of lines and recording also the logarithm of the
speed.

Second, the logarithm of the speed is unbounded, but its change
over a fixed time $T$ is bounded. Since on the initial disk the
ratio of any two speeds is at most two, we can follow the
logarithm \emph{modulo a large constant} without losing track of
the ratio.

For this purpose, identify the oriented Grassmannian with $SM$, put $f=f_T$ and
take $P>4(1+\log M_T)$. On $\wh M=SM\times(\R/P\Z)$ consider
\[
 \wh f(x,v,l)=\left(fx,\frac{Df(x)v}{|Df(x)v|},
                          l+\log|Df(x)v|\pmod P\right).
\]
Use the Sasaki metric and arc length respectively on the two factors. Write
$\pi:\wh M\to M$ for the projection and $\wh C=\pi^{-1}(C)$.
For a nearby field $Y$ define $\wh f_Y$ in the same way. Since
$Df_T^Y(y)Y(y)=Y(f_T^Yy)$, at regular points we have
\[
 \iota_Y(y)=\big(y,Y(y)/|Y(y)|,\log |Y(y)|\bmod P\big),\qquad
 \wh f_Y\circ\iota_Y=\iota_Y\circ f_T^Y .
\]
We use the full bundle since $\iota_Y$ need not extend to a singularity.

\ifincludeTheoremD
For use in Theorem~\ref{main} we allow a continuous weight
\else
We allow a continuous weight
\fi
$\varphi:C\to\R$ and put $\mathcal P=P(f|_C,-\varphi)$. Here
we will only need $\varphi=0$, for which $\mathcal P=T\hl(X|_C)$.

\begin{lem}\label{liftpressure}
For every continuous $\varphi:C\to\R$,
\[
           P(\wh f|_{\wh C},-\varphi\circ\pi)=P(f|_C,-\varphi).
\]
\end{lem}
\begin{proof}
The action on the oriented Grassmannian has zero fiber entropy.
Indeed, at any fixed scale cut each unit sphere into sets of
smaller diameter by a uniformly bounded number of hyperplanes
through the origin. By linearity the join of the first $N$
pullbacks on a fiber is determined by $O(N)$ hyperplanes, hence
has only polynomially many atoms. The remaining circle extension
is isometric. The conclusion follows from the relative variational
principle of Ledrappier and Walters~\cite{LW}.
\end{proof}

We use Bowen's construction of adapted partitions~\cite{Bow74}
(see also \cite[Definition~3.5]{CT}). To make the cover work for
all nearby fields we fix the length of a block before varying
the field. A \emph{name} will simply be a concatenation of orbit
segments of $\wh f$ of this fixed length, with the last one
possibly truncated.

\begin{lem}\label{covers}
For every $\eps>0$ there are a neighborhood $V$ of $C$, a $C^1$
neighborhood $\mathcal U$ of $X$ and a constant $B_T>0$ such that
for each $N\ge1$ there is a finite collection
$\mathcal W_N\subset\wh C^{N+1}$ with the following properties.
\begin{enumerate}
\item For every $Y\in\mathcal U$ and $\wh y\in\wh M$ satisfying
$\pi(\wh f_Y^j\wh y)\in V$ for $0\le j\le N$, there exists
$w=(\wh x_0,\ldots,\wh x_N)\in\mathcal W_N$ such that
\[
             d(\wh f_Y^j\wh y,\wh x_j)<\eps/2,\qquad 0\le j\le N .
\]
We call $w$ a {name} of this orbit segment.
\item Writing $c_j(w)=\pi(\wh x_j)$, we have
\begin{equation}\label{weight}
 \sum_{w\in\mathcal W_N}
   \exp\left(-\sum_{j=0}^{N-1}\varphi(c_j(w))\right)
       \le B_T\exp\big(N(\mathcal P+1)\big).
\end{equation}
\end{enumerate}
\end{lem}

\begin{proof}
By Lemma~\ref{liftpressure} and the definition of pressure, for
$L$ sufficiently large a maximal $(L,\eps/4)$-separated set
$E\subset\wh C$ satisfies
\[
 \sum_{\wh x\in E}
 \exp\left(-\sum_{j=0}^{L-1}\varphi(f^j\pi(\wh x))\right)
 \le \exp\big(L(\mathcal P+1)\big).
\]
Since $E$ is $(L,\eps/4)$-spanning, compactness and continuous
dependence on the vector field give $V$ and $\mathcal U$ such that
for every $Y\in\mathcal U$ and $\wh y\in\pi^{-1}(V)$ some
$\wh x\in E$ satisfies
\[
          d(\wh f_Y^j\wh y,\wh f^j\wh x)<\eps/2,\qquad 0\le j<L .
\]
Given $N\ge1$, write $N=hL+r$, $0\le r<L$. Concatenate $h$ blocks
of length $L$ and one of length $r+1$, each starting at a point of $E$.
Applying the preceding observation at times $0,L,\ldots,hL$ gives the first
assertion. Summing over $E^{h+1}$ bounds
the left hand side of \eqref{weight} by
\[
          |E|e^{r\|\varphi\|_\infty}\exp\big(hL(\mathcal P+1)\big).
\]
As $r<L$, this proves the lemma.
\end{proof}

Consider a patch as in Proposition~\ref{create} with $U\subset V$
and $Y_a\in\mathcal U$. For $N\ge1$, we say that $w\in\mathcal W_N$
is a name of $b=(a,\theta)\in S$ if it is a name of the lifted orbit
of $\iota_{Y_a}(Q(b))$ from step $0$ through step $N$. The following
lemma allows us to use any point with this name as the reference point.

\begin{lem}\label{scalednames}
Given $\rho>0$, we can choose $\eps>0$ and the neighborhoods
$V$ and $\mathcal U$ in Lemma~\ref{covers} sufficiently small so
that for every $N\ge1$, any two points
$b,b'\in S$ with a common name $w\in\mathcal W_N$ satisfy
\eqref{close} at every step $0\le j\le N$.
\end{lem}
\begin{proof}
Put $y=y_j(b')$ and $v'=Y_{a'}(y)$. The two lifts are within
$\eps<1$ of one another. In particular
$\log|v'|-\log|v_j|$ is within $\eps$ of a multiple of $P$.
This multiple is zero initially by the bound on the ratio of
speeds. Since the difference changes by at most $2\log M_T$
per step, the choice of $P$ prevents a change of multiple. Thus
\[
                       e^{-\eps}\le |v'|/|v_j|\le e^\eps .
\]
The closeness of the directions now gives
$|\mathsf T v'-v_j|=O(\eps)|v_j|$.

Away from the singularities, $d(x_j,y)<\eps$ suffices for the
distance estimate. Near each singularity of $C$ all the fields
$Y_a$ have a common zero $\sigma'$ by Proposition~\ref{create}.
In a small chart about this singularity they are uniformly
bi-Lipschitz as maps into $\R^{\dim M}$. Consequently
\[
 |Y_a(y)-Y_{a'}(y)|\le \|Y_a-Y_{a'}\|_{C^1}|y-\sigma'|
                 \le C_2\|Y_a-Y_{a'}\|_{C^1}|v'|.
\]
Comparing the two velocities in the chart instead of by parallel
transport costs at most $O(\eps)|v'|$. The inverse Lipschitz bound for $Y_a$ now gives
\[
       d(x_j,y)\le C_3\big(\eps+\|Y_a-Y_{a'}\|_{C^1}\big)|v_j|.
\]
\end{proof}

Finally we are ready to prove Proposition \ref{count}. 
\begin{proof}[Proof of Proposition~\ref{count}]
Fix $\alpha,T$ and the cone as in Lemma~\ref{pair}. For the given
section fix the short flight in \eqref{movefield}, hence $\tau_0$
and $K$. Choose $u$ as in Lemma~\ref{pair}, then $\rho$ and the
neighborhood of $X$ by Lemma~\ref{onestep}. Apply
Lemmas~\ref{covers} and~\ref{scalednames} with $\varphi=0$, taking
$\eps$ small and shrinking the neighborhoods as necessary.

Take a compact neighborhood $U$ of $C$ contained in $V$. By
Proposition~\ref{create} we can fix $c_*$ before prescribing the
delay. Since $K_T$ is also independent of the delay, we may now
choose $m$ by \eqref{wait} and construct the moving patch with
$H=mT$. This fixes $S$ once and for all.
Fix $N\ge1$. Recall that for each $b=(a,\theta)\in S$, the
entire orbit of $Q(b)$ under $Y_a$ stays in $U\subset V$.
Thus by Lemma~\ref{covers} the lifted orbit of $Q(b)$ admits
a name in $\mathcal W_N$. For each $w\in\mathcal W_N$, denote
by $S_w$ the set of points in $S$ admitting the name $w$.
Since we have taken $\varphi=0$, \eqref{weight} gives
\[
       S=\bigcup_{w\in\mathcal W_N}S_w,\qquad
       \#\mathcal W_N\le B_T\exp\big(N(T\hl(X|_C)+1)\big).
\]

We now estimate the diameter of each nonempty $S_w$. Take any
$b\in S_w$ and use the orbit of $Q(b)$ as the reference orbit.
By Lemma~\ref{scalednames}, every point of $S_w$ satisfies
\eqref{close} with respect to $b$ at all steps $0\le j\le N$.
In particular, we can project all these orbits onto the same
sequence of normal sections. For any two distinct points
$b_1,b_2\in S_w$, the area spanned by the projected chord
and the reference velocity grows by a factor of at least
$e^{\alpha NT}$ by Lemma~\ref{pair}. Since the initial area
controls $|b_1-b_2|$ and the final area is bounded by $M_0$,
we obtain from \eqref{diameter} that
\[
                 \diam S_w\le \frac{M_0}{c_*}e^{-\alpha NT}.
\]

Consequently, putting $r_N=(2M_0/c_*)e^{-\alpha NT}$, we have
\[
          N(r_N,S)\le B_T\exp\big(N(T\hl(X|_C)+1)\big).
\]
Since $r_N$ decreases exponentially to zero, we conclude that
\[
 \ub S=\limsup_{N\to\infty}
       \frac{\log N(r_N,S)}{-\log r_N}
       \le\frac{T\hl(X|_C)+1}{\alpha T}.
\]
On the other hand, the moving patch was chosen in
Proposition~\ref{create} so that $\ub S\ge q+t$.
This proves \eqref{joint}.
\end{proof}

\section{Entropy bounds and spectral decomposition}\label{motion}

\subsection{Proofs of Theorems~\ref{a} and~\ref{robust}}

\begin{proof}
Fix $\Sigma,d$ as in Proposition~\ref{create} and put
$q=k-\dim\Sigma$. Take $0<t<d$ if $d>0$ and $t=0$ otherwise.
By Proposition \ref{count}, for $0<\alpha<\lambda$ and all large integers $T$,
\[
             \alpha(q+t)\le \hl(X|_C)+\frac1T .
\]
The patch may depend on $T$, but $q$ and $t$ do not.
Let $T\to\infty$, then $\alpha\uparrow\lambda$ and $t\to d$ to obtain
\[
                  \hl(X|_C)\ge\lambda(q+d).
\]
For $X\in\cR$ and $\Sigma\in\mathcal T(C)$ this is \eqref{codim}.
For each full outgoing sphere $S_\sigma$ we have $q=1$. Taking
the maximum over $\sigma\in C\cap\Sing(X)$ gives \eqref{basic}
by \eqref{du}. For an isolated class the dimension formula follows
from \eqref{e.d}.

For a robustly nontrivial $\sigma$, take $\Sigma=S_\sigma$ and
$d=e_\sigma$. We obtain $\hl(X|_C)\ge\lambda(1+e_\sigma)>0$,
so $C$ contains a periodic orbit by \cite[Theorem~B]{PYY21}.
\end{proof}

\subsection{Regular strong unstable plaques}

Suppose that $F^{cu}=F^2\oplus E^{uu}$ is a dominated splitting
with $\dim F^2=2$ and $E^{uu}$ uniformly expanding. In this case
one can also measure the transverse dimension on a small closed
strong unstable plaque $D_x\subset W^{uu}_{\rm loc}(x)$ centered
at any regular point $x\in W^u(\sigma)\cap C$.

By backward contraction $D_x\subset W^u(\sigma)$. Moreover,
$X(x)\in F^2(x)$ since the velocity is bounded in positive time.
Thus $D_x$ and $S_\sigma$ are both cross sections to the flow
in $W^u(\sigma)$. Following the orbit of $x$ back into
$W^u_{\rm loc}(\sigma)$ and then to $S_\sigma$ gives, after
shrinking $D_x$, a $C^1$ diffeomorphism of $D_x$ onto a patch of
$S_\sigma$. This holonomy preserves membership in $\Inv_X U$ for
every $U$. Consequently $d(D_x,C)\le\du(C)$, and for $X\in\cR$,
\[
                   \hl(X|_C)\ge\lambda\big(1+d(D_x,C)\big).
\]

\subsection{Proof of Corollary~\ref{star}}\label{proofstar}

For finiteness we only need the one parameter used to move
the full outgoing sphere.

\begin{proof}
Take $X\in\Star\cap\cR$ satisfying the generic conclusions of
\cite[Theorem~A]{PYY23} and \cite[Proposition~4.8]{PYY21}.
If a nontrivial class $C$ has zero entropy, the dichotomy in
\cite{PYY23} implies that $C$ contains a singularity $\sigma$
and is sectional hyperbolic for $X$ or $-X$. We may reverse time
since $\cR$ is invariant under time reversal. The sectional bundle
contains the flow direction at every regular point, %Taking limits along the two orbits in Lemma~\ref{lem:exit} gives both a stable and an unstable direction in $F(\sigma)$, 
so $\dim F\ge2$.
Theorem~\ref{a} now gives $\hl(X|_C)\ge\lambda>0$,
a contradiction.

Thus every nontrivial class is isolated and contains a periodic
orbit by \cite[Theorem~A]{PYY23}, and coincides with the homoclinic
class of this orbit by \cite[Proposition~4.8]{PYY21}. Trivial
classes are isolated by hyperbolicity. Since any Hausdorff limit
of distinct classes is contained in a single class by
Lemma~\ref{lem:closed}, isolation of all classes implies finiteness.

\medskip
\noindent\emph{Following the classes under perturbation.}
To rule out the splitting of a class under perturbation we mark
one critical element in each class. This is possible for
\emph{every} star vector field. If a class contains no singularity, take an
ergodic measure on it. By Shi, Gan and Wen
\cite[Theorem~5.6 in the preprint]{SGW}, its support meets the
homoclinic class of a periodic orbit. This orbit therefore belongs
to the given class. Since any finite collection of critical
elements in distinct classes remains in distinct classes by
Lemma~\ref{lem:closed}, the number $N$ of classes is lower
semicontinuous on $\Star$, allowing the value $+\infty$.

By Baire's theorem we may take $X$ also to be a continuity point
of $N$. Since $N(X)$ is finite, $N$ is constant near $X$. Choose pairwise
disjoint compact isolating neighborhoods $U_i$ of the classes
$C_i(X)$ and mark a critical element $\gamma_i$ in each.
For every nearby $Y$ the classes $C_i(Y)=C_Y(\gamma_i(Y))$ lie
in the respective interiors by Lemma~\ref{lem:closed} and exhaust
all the classes. In particular,
\[
             \CR(Y)\cap U_i=C_i(Y)=\Inv_Y U_i .
\]
Indeed, if the entire orbit of a point stays in $U_i$, both its
$\alpha$- and $\omega$-limit sets lie in $C_i(Y)$, so the point
is chain related to this class. For a trivial class we take $U_i$
small enough that only the continued critical element remains.
If all classes are trivial this finishes the proof near $X$.

\medskip
\noindent\emph{A common entropy threshold.}
Recall that the open dense set in \cite[Theorem~B]{PYYspec}
may depend on the threshold $h>0$. To apply this theorem once to
all nontrivial classes, we need a single $h$ which still works
when we perturb $X$.

Each nontrivial homoclinic class $C_i(X)$ contains a transverse
homoclinic orbit. By the Smale--Birkhoff theorem we can choose
a horseshoe in $\operatorname{int}U_i$. Its continuation stays in
$U_i$, hence in $C_i(Y)$, and its entropy stays bounded away
from zero since the return times remain bounded. Making one such
choice for each of the finitely many nontrivial classes, we can
fix $h>0$ so that throughout a neighborhood of $X$,
\[
        h_i(Y):=\hl(Y|_{C_i(Y)})>h
        \quad\text{whenever }C_i(X)\text{ is nontrivial}.
\]
By \cite[Theorem~B]{PYYspec}, on an open dense subset of this
neighborhood each such class has a unique measure of maximal
entropy $\mu_i(Y)$ for the flow.

Intersect this open dense subset with the one given by Bonatti
and da Luz \cite[Theorem~4]{BdL}. Every nontrivial $C_i(Y)$ is
then multi-singular hyperbolic in the sense of
\cite[Definition~2.6]{PYYspec}, since all its singularities are
active by Lemma~\ref{lem:exit}. See
\cite[Remark~1.4 and Proposition~2.10]{PYYspec}.
As $C_i(Y)$ is isolated and has positive entropy, $h_i$ is
continuous by \cite[Theorem~F]{PYYspec} applied to the zero
potential. The proof in \cite[\S4.4]{PYYspec} applies to our
fixed $U_i$. Indeed, horseshoes approximating the entropy persist
in $\operatorname{int}U_i$, and the nearby classes lie in any
prescribed neighborhood of $C_i(Y)$.

For $Y_n\to Y$ in this open set, any weak-$*$ limit $\mu$ of
$\mu_i(Y_n)$ is invariant under the flow of $Y$ and supported on
$\Inv_Y U_i$. Along the corresponding subsequence, joint upper
semicontinuity of metric entropy \cite[\S4.4]{PYYspec} gives
\[
 h_\mu(f_1^Y)\ge\limsup_n h_{\mu_i(Y_n)}(f_1^{Y_n})
              =h_i(Y).
\]
Hence $\mu=\mu_i(Y)$ by uniqueness, proving continuity.

Finally, since the $U_i$ are disjoint we may change the speed
independently on the different classes. Multiply $Y$ by a smooth
positive function equal to a constant $c_i$ on each $U_i$.
This preserves the chain recurrence classes and replaces $h_i(Y)$
by $c_i h_i(Y)$. Choosing the $c_i$ arbitrarily close to one makes
all positive entropies distinct, and this property is open by
continuity. Taking the union of these open sets and the neighborhoods
with only trivial classes proves the corollary.
\end{proof}

\section{A four-dimensional class without Lyapunov stability}\label{sec:geometry}

We prove Proposition~\ref{prop:geometry}. Start with a geometric
Lorenz attractor and add an expanding direction, with a trapping
region on either side of the attractor. The singularity now has a
two-dimensional unstable manifold. Part of this manifold escapes
to each of the two trapping regions. Since the punctured unstable
disk is connected, some orbit must escape to neither region.

This argument persists under perturbation, even if the two unstable
eigenvalues become complex. The question is why an orbit that does
not escape should be chain related to the singularity.

\subsection{The product and its extension}

Let $A$ be a geometric Lorenz attractor for a vector field $Z$ in
a trapping block $V$ in a three-ball~\cite{GuckWilliams}. We use
the model in \cite[Definition~2.4 and Lemma~3.2 of the preprint]{STW}.
The attractor is singular hyperbolic and the eigenvalues at its
unique singularity $a$ are $-s,-c,u$, with $s>u>c>0$.

Recall that every orbit in $A\setminus W^s(a)$ meets the interior
of the extended rectangular cross section. In coordinates $(x,y)$
on this section the line $x=0$ lies in $W^s(a)$ and the return
map off this line has the form
\[
 (x,y)\longmapsto (g(x),h(x,y)),\qquad
 \inf |g'|>1,\quad \sup |\partial_y h|<1 .
\]
Its image lies in the interior of the rectangle. In particular,
$W^s(a)$ contains a dense family of vertical segments extending
across the rectangle. Indeed, the iterated preimages of $0$ under
$g$ are dense, since any interval avoiding them would grow
indefinitely without crossing the discontinuity.

Embed $U=V\times[-2,2]$ in a coordinate ball of the given
four-manifold and put
\[
                    X_0(x,z)=(Z(x),\xi(z)).
\]
Choose $\xi$ with precisely three zeros $0,\pm1$, and take
$\xi'(0)=u$ and $\xi'(\pm1)=-b$ for some $c<b<s$. The block
$U$ is trapping, and projection onto the second factor shows that
the chain recurrence classes in $U$ are
\[
           A\times\{0\},\qquad A\times\{-1\},\qquad A\times\{1\},
\]
where the last two copies are attractors. At $\sigma=(a,0)$ the
unstable block is $u\,\mathrm{Id}$. Take a product metric making
the eigenbasis at $\sigma$ orthonormal. Adding a small infinitesimal
rotation on this plane with a cutoff near $\sigma$ gives a nonreal
pair of eigenvalues.

We check singular hyperbolicity of the three classes. Let $F_A$
be the center-unstable plane of $A$. For $c<c'<\min\{b,u\}$ we have
\[
                  m(Df_t^Z|_{F_A})\ge K^{-1}e^{-c't},
                  \qquad t\ge0 .
\]
Indeed, the least exponent on $F_A$ is $-c$ at $a$ and zero for
every regular ergodic measure. If the estimate failed, empirical
measures of unit vectors violating it for times tending to infinity
would give an invariant measure for the normalized tangent flow
on $F_A$ with mean logarithmic growth at most $-c'$.

At height zero the center-unstable bundle is $F_A\oplus\R\partial_z$.
In its second exterior power the summand $\wedge^2 F_A$ expands
by assumption and $F_A\wedge\partial_z$ expands at rate $u-c'>0$.
At heights $\pm1$ we add $\R\partial_z$ to the strong stable bundle
instead. Domination follows from $b>c'$.

We now extend $X_0$ to a star vector field on the whole
manifold. Round the corners of $U$ inwards, keeping
$A\times[-1,1]$ in its interior. On the complement take the
gradient of a Morse function which is constant on the boundary
and increases towards it in a collar. Both fields increase this
function in the collar, so we can interpolate there. The only
chain recurrent points outside $U$ are the hyperbolic critical
points of the function. By upper semicontinuity of the chain
recurrent set, all critical elements of nearby fields lie in
disjoint small neighborhoods of these points and of the three
classes in $U$. The former neighborhoods isolate the continued
singularities, and the latter have singular hyperbolic maximal
invariant sets. All periodic orbits in these sets are hyperbolic
by sectional expansion on planes containing the flow direction.
This proves the star property.

\subsection{The orbits which do not escape}

Fix disjoint trapping blocks around the two outer attractors in
$\operatorname{int}U$. For $Y$ close to $X_0$ denote by $B_\pm(Y)$
the open sets of points eventually entering their respective
interiors, and put
\[
          \Delta_Y=\Inv_Y\big(U\setminus(B_+(Y)\cup B_-(Y))\big).
\]
Since entrance in finite time is open in $(Y,x)$, the sets
$\Delta_Y$ vary upper semicontinuously. We have
$\Delta_{X_0}=A\times\{0\}$. Consequently $\Delta_Y$ admits a
singular hyperbolic splitting $\Es\oplus F$ of ranks one and three
with a common sectional rate $\lambda_0>0$, and $\sigma_Y$ is its
only singularity. Also $C_Y(\sigma_Y)\subset\Delta_Y$ by
Lemma~\ref{lem:closed} and invariance.

The two branches of the unstable manifold of $0$ for $\xi$,
lifted over $a$, enter different trapping blocks. By continuity,
the punctured local unstable disk of
$\sigma_Y$ still meets both $B_+(Y)$ and $B_-(Y)$. Take a path
in this disk joining the two open sets and let $q$ be a point on
the path outside both. Then $\omega(q)\subset\Delta_Y$. To obtain
a chain from $q$ back to $\sigma_Y$ it suffices to prove the
following lemma.

\begin{lem}\label{lem:georeturn}
For every $Y$ sufficiently close to $X_0$, every nonempty compact
invariant set $K\subset\Delta_Y$ meets $\overline{W^s(\sigma_Y)}$.
\end{lem}

\begin{proof}
Suppose there are counterexamples $K_n$ for $Y_n\to X_0$.
In particular $K_n$ contains no singularity. We will find a point
of $K_n$ with an unstable disk large enough to cross
$W^s(\sigma_{Y_n})$. This gives a contradiction, since the negative
orbit of an intersection point accumulates on $K_n$.

How large a disk can we expect? In a normal section the natural
unit of length is the flow speed. We first explain why a point of
minimum speed in $K_n$ has an unstable disk of uniform size in
these units.

\medskip
\noindent\emph{The size of the unstable disk.}
Write $Y=Y_n$, $R(p)=|Y(p)|$ and $N_p=Y(p)^\perp$. Use the
normal coordinates $v\mapsto\exp_p(R(p)v)$, $v\in N_p$.
The linear Poincar\'e flow $\Psi_t$ has the dominated splitting
\[
             N_p=H_p\oplus G_p,\qquad
             H_p=\pi_p\Es(p),\quad G_p=F(p)\cap N_p ,
\]
where $\pi_p$ denotes orthogonal projection onto $N_p$. Indeed,
$Y(p)\in F(p)$, and projection along the flow preserves domination.
In the above coordinates the derivative of the sectional map is
the scaled linear Poincar\'e flow
\[
       \Psi_t^*(p)=\frac{R(p)}{R(f_t^Yp)}\Psi_t(p).
\]
For $p_j=f^Y_{-jT}p$ write $C_j=\Psi_T^*(p_j)|_{G_{p_j}}$.
Sectional expansion gives
\[
       R(p_{j-1})\,|\Psi_T(p_j)v|
          \ge c_0e^{\lambda_0T}R(p_j)|v|,
           \qquad v\in G_{p_j}.
\]
Thus one speed ratio comes from sectional expansion and another
from the change of scale. For $T$ sufficiently large we obtain
\begin{equation}\label{eq:geoscale}
        \prod_{j=1}^l\|C_j^{-1}\|
            \le 16^{-l}\left(\frac{R(p)}{R(p_l)}\right)^2 ,
            \qquad l\ge1 .
\end{equation}

We use Liao's estimate on the size of invariant manifolds
\cite[Theorem~5.4 of the preprint]{SGW}, applied in negative time.
If the product in \eqref{eq:geoscale} is at most $8^{-l}$ for every
$l\ge1$, there is an unstable disk through $p$ which in the scaled
section is a graph over the $d$-ball of $G_p$ with arbitrarily
prescribed small slope. For fixed slope, $d>0$ is independent of
$n$ and $p$.

We recall why the estimate is uniform here. For fixed $T$ the
scaled sectional maps are defined on a common ball and their
derivatives are equicontinuous there. This follows from
$Y_n\to X_0$ in $C^1$ and the implicit function theorem, since the
two speeds are comparable and the rescaled field has unit speed
at the center of the terminal section. In the graph transform take
\[
        d_j=d\prod_{i=1}^j 2\|C_i^{-1}\|\le d4^{-j}.
\]
Take $T$ large enough that
$\|\Psi_T^*(p_j)|_{H_{p_j}}\|\cdot\|C_j^{-1}\|<1/4$ by domination.
The graph transform then preserves the prescribed slope bound on
small graphs through zero. Their images cover the preceding ball of
radius $d_{j-1}$, since the $G$-component of the map on a graph,
followed by $C_j^{-1}$, is $C^1$ close to the identity on the
$d_j$-ball. Here the inverses are uniformly bounded for fixed $T$.
Starting with a flat disk at $p_L$, we obtain graphs at $p$ over
the same $d$-ball. Take a uniformly convergent subsequence as
$L\to\infty$. Each point on the limiting graph has successive
backward intersections within $O(d_j)$ of $p_j$ in the scaled
sections. In particular its negative orbit accumulates on $K_n$.

\medskip
Choose $x_n$ minimizing $|Y_n|$ on $K_n$. Pass to a subsequence with
$x_n\to x\in A\times\{0\}$. At $p=x_n$ the speed ratio in
\eqref{eq:geoscale} is at most one.

\medskip
\noindent\emph{Case 1. The limit $x$ is regular.}
By minimality the speed along the entire orbit of $x$ is bounded
below by $|X_0(x)|>0$. Thus $x\notin W^s(\sigma)$. Follow its
orbit to the interior of the product section with coordinates
$(x_{\rm hor},y,z)$, where $y$ is the stable coordinate of the
Lorenz section.

The image of $G_x$ under this flight to the section is transverse
to the vertical $y$-direction. Indeed, vertical vectors contract
under successive returns, while vectors in $F$ transverse to the
flow expand modulo the flow by sectional expansion and boundedness
of the speed. It follows that the unstable disks at $x_n$, taken
with sufficiently small slope, give graphs of uniformly bounded
slope over a common ball in $(x_{\rm hor},z)$ about the limiting
point. Here the disks have a uniform radius even in the original
metric, and we only use continuous dependence over one fixed flight.

Shrink this ball so that all graph heights lie in the middle half
of a fixed vertical interval inside the section. Choose an iterated
preimage $w$ of $0$ under $g$ with $(w,0)$ in the half-ball.
The vertical segment over $(w,0)$ in this interval lies in
$W^s(\sigma)$. It enters the local stable manifold in bounded time.
Consequently, for large $n$ the section contains a $C^1$-close arc
in $W^s(\sigma_{Y_n})$, obtained by pulling back the continued local
stable manifold. Its endpoints lie on opposite sides of the graph,
giving the desired intersection.

\medskip
\noindent\emph{Case 2. The limit $x$ is $\sigma$.}
The disk at $x_n$ may now be too small to reach the stable manifold.
We shall move backwards from the point of minimum speed until
the velocity is nearly in the weak stable direction. This will
bring the stable manifold close to the center of the scaled
section. We must check that we still have a disk of radius $d$
there.

Put $B=DX_0(\sigma)$ and pass to a limit $v$ of the unit velocities
at $x_n$. We have $v\in F(\sigma)$ and, for each fixed $t\in\R$,
\[
     |e^{tB}v|=\lim_{n\to\infty}
       \frac{|Y_n(f_t^{Y_n}x_n)|}{|Y_n(x_n)|}\ge1 .
\]
In particular the weak stable component $v_s$ of $v$ is nonzero.
Writing $v_u$ for its unstable component, we see that
\[
          |e^{-hB}v|^2=e^{2ch}|v_s|^2+e^{-2uh}|v_u|^2
\]
is increasing for $h\ge0$, by convexity and minimality at zero.

Fix $h>0$ and set $p=f^{Y_n}_{-h}x_n$. For each fixed $l$ the
ratio $R(p)/R(p_l)$ tends to $|e^{-hB}v|/|e^{-(h+lT)B}v|\le1$.
For all $l$ it is bounded by $R(p)/R(x_n)$, which is bounded
independently of $n$ for this $h$. Thus \eqref{eq:geoscale} gives
the required bound $8^{-l}$ for all large $l$ uniformly in $n$,
and then for the finitely many remaining $l$ once $n$ is large.

We may therefore let $h=h_n\to\infty$ sufficiently slowly so that
the points $p=f^{Y_n}_{-h_n}x_n$ still have these disks, $p\to\sigma$
and $Y_n(p)/R(p)\to v_s/|v_s|=:v_0$. In a chart about $\sigma$
we have $|p-\sigma_{Y_n}|=O(R(p))$ by hyperbolicity. Taylor
expansion at $\sigma_{Y_n}$ gives
\[
              \frac{p-\sigma_{Y_n}}{R(p)}\longrightarrow B^{-1}v_0
                       \in E^s(\sigma).
\]
Thus in coordinates centered at $p$ and rescaled by $R(p)$ the
local stable manifolds converge on bounded balls in $C^1$ to the
plane $E^s(\sigma)$ through the origin. Since $v_0$ is weak
stable, the traces in the scaled normal sections converge to the
strong stable line. On the other hand,
$G_p\to F(\sigma)\cap v_0^\perp=E^u(\sigma)$. Thus a short segment
of the stable trace with endpoints close to the two points at
distance $d/2$ on the strong stable line crosses the graph over
the $d$-ball of $G_p$. This gives the desired intersection also
in this case. Compare with \cite[Lemma~3.11 of the preprint]{PYY23}.
\end{proof}

\begin{proof}[Proof of Proposition~\ref{prop:geometry}, conclusion]
By Lemma~\ref{lem:georeturn} take
$z\in\omega(q)\cap\overline{W^s(\sigma_Y)}$. Then
$q\dashv_Y z\dashv_Y\sigma_Y$ by closedness of the chain
relation, while $\sigma_Y\dashv_Y q$ since $q\in W^u(\sigma_Y)$.
This proves robust nontriviality. Backward iterates of either
escaping point approach $\sigma_Y$, yet their positive orbits
enter a trapping block disjoint from the class. This rules out
Lyapunov stability.

Theorem~\ref{robust} now gives the common entropy bound $\lambda_0$
and a periodic orbit. Since $X_0$ is star, Corollary~\ref{star}
gives robust isolation on an open dense subset and the homoclinic
class assertion for generic $Y$.
\end{proof}


\begin{thebibliography}{99}

\bibitem{Aoki} N. Aoki.
\href{https://doi.org/10.1007/BF02584810}{The set of Axiom A diffeomorphisms with no cycles}.
\emph{Bol. Soc. Brasil. Mat.} (N.S.) \textbf{23} (1992), 21--65.

\bibitem{BdL}
C. Bonatti and A. da Luz.
\href{https://doi.org/10.4171/JEMS/1064}{Star flows and multisingular hyperbolicity}.
\emph{J. Eur. Math. Soc.} \textbf{23} (2021), 2649--2705.

\ifincludeTheoremD
\bibitem{Bow} R. Bowen.
Entropy-expansive maps. \emph{Trans. Amer. Math. Soc.} \textbf{164} (1972),
323--331.
\fi

\bibitem{Bow74} R. Bowen.
Maximizing entropy for a hyperbolic flow.
\emph{Math. Systems Theory} \textbf{7} (1974), 300--303.

\bibitem{CT} V. Climenhaga and D. J. Thompson.
\href{https://doi.org/10.1016/j.aim.2016.07.029}{Unique equilibrium states for flows and homeomorphisms with non-uniform
structure}. \emph{Adv. Math.} \textbf{303} (2016), 745--799.

\bibitem{daLuz} A. da Luz.
Star flows with singularities of different indices.
Preprint, \href{https://arxiv.org/abs/1806.09011}{arXiv:1806.09011}.

\ifincludeTheoremD
\bibitem{FS} D.-J. Feng and K. Simon.
\href{https://doi.org/10.1017/etds.2022.41}{Dimension estimates for $C^1$ iterated
function systems and repellers. Part I}. \emph{Ergodic Theory Dynam.
Systems} \textbf{43} (2023), 2673--2706.
\fi

\bibitem{Franks} J. Franks.
\href{https://doi.org/10.1090/S0002-9947-1971-0283812-3}{Necessary conditions for stability of diffeomorphisms}.
\emph{Trans. Amer. Math. Soc.} \textbf{158} (1971), 301--308.

\bibitem{GanWen}
S. Gan and L. Wen.
\href{https://doi.org/10.1007/s00222-005-0479-3}{Nonsingular star flows satisfy Axiom A and the no-cycle condition}.
\emph{Invent. Math.} \textbf{164} (2006), 279--315.

\bibitem{GY}
S. Gan and D. Yang.
\href{https://doi.org/10.24033/asens.2351}
{Morse-Smale systems and horseshoes for three dimensional singular flows}.
\emph{Ann. Sci. \'Ec. Norm. Sup\'er.} (4)
\textbf{51} (2018), no.~1, 39--112.

\bibitem{GuckWilliams} J. Guckenheimer and R. F. Williams.
Structural stability of Lorenz attractors. \emph{Publ. Math. Inst. Hautes
\'Etudes Sci.} \textbf{50} (1979), 59--72.

\bibitem{Hayashi} S. Hayashi.
\href{https://doi.org/10.1017/S0143385700006726}{Diffeomorphisms in $\mathcal F^1(M)$ satisfy Axiom A}.
\emph{Ergodic Theory Dynam. Systems} \textbf{12} (1992), 233--253.

\bibitem{HayashiFlow} S. Hayashi.
\href{https://doi.org/10.2307/2951824}{Connecting invariant manifolds and the solution of the $C^1$ stability and $\Omega$-stability conjectures for flows}.
\emph{Ann. of Math.} (2) \textbf{145} (1997), 81--137.
\href{https://doi.org/10.2307/121106}{Correction}, \emph{ibid.}
\textbf{150} (1999), 353--356.

\bibitem{HPS} M. W. Hirsch, C. C. Pugh and M. Shub.
\emph{Invariant Manifolds}. Lecture Notes in Math. \textbf{583}, Springer, 1977.

\bibitem{LW}
F. Ledrappier and P. Walters.
A relativised variational principle for continuous transformations.
\emph{J. London Math. Soc.} (2)
\textbf{16} (1977), no.~3, 568--576.

\bibitem{LiWen} C. Li and L. Wen.
$\mathcal X^*$ plus Axiom A does not imply no-cycle.
\emph{J. Differential Equations} \textbf{119} (1995), 395--400.

\bibitem{LGW} M. Li, S. Gan and L. Wen.
\href{https://doi.org/10.3934/dcds.2005.13.239}{Robustly transitive singular sets via approach of an extended linear Poincar\'e flow}.
\emph{Discrete Contin. Dyn. Syst.} \textbf{13} (2005), 239--269.


\bibitem{LYYZ} M. Li, F. Yang, J. Yang and R. Zheng.
A countable partition for singular flows based on filtration structure:
construction and application. In preparation.


\bibitem{LYYZ26} M. Li, F. Yang, J. Yang and R. Zheng.
A lower bound of entropy for singular hyperbolic
chain recurrence classes. Unpublished manuscript, 2026.

\bibitem{Liao} S. T. Liao.
A basic property of a certain class of differential systems.
\emph{Acta Math. Sinica} \textbf{22} (1979), 316--343 (in Chinese).

\bibitem{LiaoII} S. T. Liao.
Obstruction sets. II. \emph{Acta Sci. Natur. Univ. Pekinensis}
(1981), no.~2, 1--36 (in Chinese).

\bibitem{Mane} R. Ma\~n\'e.
\href{https://doi.org/10.1016/0040-9383(78)90005-8}{Contributions to the stability conjecture}.
\emph{Topology} \textbf{17} (1978), 383--396.

\bibitem{ManeStab} R. Ma\~n\'e.
\href{https://www.numdam.org/item/PMIHES_1987__66__161_0/}{A proof of the $C^1$ stability conjecture}.
\emph{Publ. Math. Inst. Hautes \'Etudes Sci.} \textbf{66} (1987), 161--210.

\bibitem{MM} R. Metzger and C. A. Morales.
Sectional-hyperbolic systems. \emph{Ergodic Theory Dynam. Systems}
\textbf{28} (2008), 1587--1597.

\bibitem{MPP} C. A. Morales, M. J. Pacifico and E. R. Pujals.
Singular hyperbolic systems. \emph{Proc. Amer. Math. Soc.}
\textbf{127} (1999), 3393--3401.

\bibitem{MPP04} C. A. Morales, M. J. Pacifico and E. R. Pujals.
\href{https://annals.math.princeton.edu/2004/160-2/p01}{Robust transitive singular sets for $3$-flows are partially hyperbolic attractors or repellers}.
\emph{Ann. of Math.} (2) \textbf{160} (2004), 375--432.

\bibitem{MPR} C. G. T. Moreira, M. J. Pacifico and S. Roma\~na Ibarra.
\href{https://doi.org/10.1090/bull/1657}{Hausdorff dimension, Lagrange and Markov dynamical spectra for geometric Lorenz attractors}.
\emph{Bull. Amer. Math. Soc.} (N.S.) \textbf{57} (2020), 269--292.

\bibitem{PYY21}
M. J. Pacifico, F. Yang and J. Yang.
\href{https://doi.org/10.1016/j.anihpc.2020.10.001}{Entropy theory for sectional hyperbolic flows}.
\emph{Ann. Inst. H. Poincar\'e C Anal. Non Lin\'eaire} \textbf{38}
(2021), 1001--1030. See also
\href{https://arxiv.org/abs/1901.07436v3}{arXiv:1901.07436v3}.

\bibitem{PYY23}
M. J. Pacifico, F. Yang and J. Yang.
\href{https://doi.org/10.1090/tran/8989}{An entropy dichotomy for singular star flows}.
\emph{Trans. Amer. Math. Soc.} \textbf{376} (2023), 6845--6871.
See also \href{https://arxiv.org/abs/2101.09480v1}{arXiv:2101.09480v1}.

\bibitem{PYYduke}
M. J. Pacifico, F. Yang and J. Yang.
\href{https://doi.org/10.1215/00127094-2024-0067}{Equilibrium states for the classical Lorenz attractor and sectional-hyperbolic attractors in higher dimensions}.
\emph{Duke Math. J.} \textbf{174} (2025), no.~10, 1901--2010.

\bibitem{PYYspec}
M. J. Pacifico, F. Yang and J. Yang.
An ergodic spectral decomposition theorem for singular star flows.
Preprint, \href{https://arxiv.org/abs/2506.19989v2}{arXiv:2506.19989v2}.

\bibitem{PYYZ}
M. J. Pacifico, F. Yang, J. Yang and R. Zheng.
Komuro Expansivity and Periodic Orbit Growth for Multi-Singular Hyperbolic Flows.
Preprint, \href{https://arxiv.org/abs/2608.02186}{arXiv:2608.02186}.

\bibitem{Palis} J. Palis.
\href{https://doi.org/10.1007/BF02698932}{On the $C^1$ $\Omega$-stability conjecture}.
\emph{Publ. Math. Inst. Hautes \'Etudes Sci.} \textbf{66} (1987), 211--215.

\bibitem{PaSm} J. Palis and S. Smale.
Structural stability theorems. In \emph{Global Analysis} (Berkeley, 1968),
Proc. Sympos. Pure Math. \textbf{14}, Amer. Math. Soc., 1970, 223--231.

\bibitem{Pliss} V. A. Pliss.
On a conjecture of Smale. \emph{Differ. Uravn.} \textbf{8} (1972),
268--282 (in Russian).

\bibitem{PuSh} C. C. Pugh and M. Shub.
$\Omega$-stability for flows. \emph{Invent. Math.} \textbf{11} (1970), 150--158.

\ifincludeTheoremD
\bibitem{Ru} D. Ruelle.
An inequality for the entropy of differentiable maps.
\emph{Bol. Soc. Brasil. Mat.} \textbf{9} (1978), 83--87.
\fi

\bibitem{SGW}
Y. Shi, S. Gan and L. Wen.
\href{https://doi.org/10.3934/jmd.2014.8.191}{On the singular-hyperbolicity of star flows}.
\emph{J. Mod. Dyn.} \textbf{8} (2014), 191--219.
See also \href{https://arxiv.org/abs/1310.8118v2}{arXiv:1310.8118v2}.

\bibitem{STW} Y. Shi, X. Tian and X. Wang.
\href{https://doi.org/10.1017/S147474802510114X}{A $C^r$-connecting lemma for Lorenz attractors and its application on
the space of ergodic measures}. \emph{J. Inst. Math. Jussieu}
\textbf{25} (2026), no.~1, 1--44.
See also \href{https://arxiv.org/abs/2006.08193v3}{arXiv:2006.08193v3}.

\bibitem{SYY}
Y. Shi, F. Yang and J. Yang. A countable partition for singular flows, and its application on the entropy theory. {\em Israel Journal of Mathematics} 249 (2022), 375–429.

\bibitem{Smale} S. Smale.
Differentiable dynamical systems.
\emph{Bull. Amer. Math. Soc.} \textbf{73} (1967), 747--817.

\bibitem{SmaleOmega} S. Smale.
The $\Omega$-stability theorem. In \emph{Global Analysis} (Berkeley, 1968),
Proc. Sympos. Pure Math. \textbf{14}, Amer. Math. Soc., 1970, 289--297.



\bibitem{WW} X. Wen and L. Wen. A rescaled expansiveness for flows. {\itshape Tran. Amer. Math. Soc.} {\bf 371} (2019), no. 5, 3179–-3207.


\bibitem{ZGW} S. Zhu, S. Gan and L. Wen.
\href{https://doi.org/10.3934/dcds.2008.21.945}{Indices of singularities of robustly transitive sets}.
\emph{Discrete Contin. Dyn. Syst.} \textbf{21} (2008), 945--957.
\end{thebibliography}
\end{document}